\documentclass[11pt,a4paper]{article}
\usepackage[T1]{fontenc}
\usepackage[utf8]{inputenc}
\usepackage{lmodern}
\usepackage{amsmath,amssymb,amsthm,mathtools,esint}
\usepackage[a4paper,margin=23.5mm]{geometry}
\usepackage{enumitem,booktabs,microtype,needspace}
\usepackage{tikz}
\usetikzlibrary{arrows.meta,calc}
\definecolor{GeoInk}{HTML}{183650}
\definecolor{GeoBlue}{HTML}{205587}
\definecolor{GeoSea}{HTML}{006D6C}
\definecolor{GeoLine}{HTML}{138985}
\definecolor{GeoRust}{HTML}{B6471B}
\definecolor{GeoAmber}{HTML}{D45620}
\definecolor{GeoRule}{HTML}{536E83}
\definecolor{GeoGrid}{HTML}{8AA6B8}
\definecolor{GeoFog}{HTML}{F0F6FB}
\definecolor{GeoIce}{HTML}{CEE4F4}
\definecolor{GeoSurf}{HTML}{B1E6DF}
\definecolor{GeoSand}{HTML}{FFE0BE}
\tikzset{
  geometry plate/.style={font=\small,text=GeoInk,line cap=round,line join=round,
    inner sep=2.1pt,outer sep=0pt},
  fine guide/.style={draw=GeoRule,line width=.49pt},
  fine grid/.style={draw=GeoGrid,line width=.42pt,dash pattern=on 2.8pt off 2pt},
  map arrow/.style={draw=GeoInk,line width=.85pt,-{Stealth[length=5.7pt,width=4.8pt]}},
  geo dot/.style={circle,inner sep=0pt,minimum size=4.5pt,fill=#1,draw=white,line width=.68pt},
  geo ring/.style={circle,inner sep=0pt,minimum size=3.9pt,draw=#1,fill=white,line width=.85pt},
  geo lead/.style={fine guide,preaction={draw=white,line width=1.8pt}},
  geo flow/.style={line width=1.03pt,-{Stealth[length=5.2pt,width=4.4pt]}}
}
\usepackage{caption}
\usepackage[hidelinks,unicode,hyperfootnotes=false,bookmarksnumbered]{hyperref}
\usepackage{bookmark}
\definecolor{PaperInk}{HTML}{161A20}
\definecolor{GuideInk}{HTML}{44576A}
\allowdisplaybreaks[1]
\setlist[enumerate]{label=\textup{(\roman*)},leftmargin=2.6em,itemsep=0.2em,topsep=0.3em}
\AddToHook{env/theorem/before}{\Needspace{8\baselineskip}}
\AddToHook{env/proposition/before}{\Needspace{7\baselineskip}}
\AddToHook{env/lemma/before}{\Needspace{6\baselineskip}}
\AddToHook{env/proof/before}{\Needspace{3\baselineskip}}
\AddToHook{cmd/section/before}{\par\Needspace{9\baselineskip}}
\AddToHook{cmd/subsection/before}{\par\Needspace{6\baselineskip}}
\newcommand{\R}{\mathbb R}
\newcommand{\Sn}{\mathbb S^n}
\newcommand{\dd}{\,\mathrm d}
\newcommand{\dist}{\operatorname{dist}}
\newcommand{\Vaisala}{V\"ais\"al\"a}
\newcommand{\diam}{\operatorname{diam}}
\newcommand{\ep}{\varepsilon}
\newcommand{\hs}{\mathrm{HS}}
\newcommand{\avg}[1]{\left\langle #1\right\rangle_t}
\newcommand{\Div}{\operatorname{div}}

\theoremstyle{plain}
\newtheorem{theorem}{Theorem}[section]
\newtheorem{lemma}[theorem]{Lemma}
\newtheorem{proposition}[theorem]{Proposition}

\theoremstyle{definition}
\newtheorem{remark}[theorem]{Remark}
\newtheorem{example}[theorem]{Example}
\makeatletter
\newcommand{\resultmark}[1]{%
  \bookmark[level=2,dest=\@currentHref]{Theorem \thetheorem\space #1}\ignorespaces}
\makeatother
\newenvironment{vaisalaproblem}[2]{%
  \par\addvspace{.52\baselineskip}\Needspace{6\baselineskip}%
  \pdfbookmark[2]{Problem #1\space #2}{vaisala.problem.#1}%
  \noindent \textbf{Problem~#1} (\Vaisala).\enspace\ignorespaces
}{\par\addvspace{.52\baselineskip}\ignorespacesafterend}
\numberwithin{equation}{section}
\makeatletter
\renewcommand{\@maketitle}{%
  \newpage\null\vskip .7em%
  \begin{center}%
    {\Large\bfseries \@title\par}%
    \vskip 1.25em%
    {\normalsize\lineskip .5em%
      \begin{tabular}[t]{c}\@author\end{tabular}\par}%
    \vskip .25em%
    {\large\@date}%
  \end{center}%
  \par\vskip .6em}
\makeatother
\renewenvironment{abstract}{%
  \par\small\begin{list}{}{\leftmargin=1.3em\rightmargin=1.3em
    \topsep=2pt\parsep=0pt\itemsep=0pt}\item\relax
  \noindent\textbf{Abstract.}\kern.65em\ignorespaces
}{\par\end{list}\vspace{.55em}}
\newenvironment{frontmatterinfo}{%
  \begin{small}\begin{list}{}{\leftmargin=1.3em\rightmargin=1.3em
    \topsep=0pt\parsep=0pt\itemsep=0pt}\item\relax
}{\par\end{list}\end{small}}
\hypersetup{pdflang={en},pdfauthor={ Bian Yao Kai, Ti Ren Huang, Cui Xin Yu},
 pdftitle={Dimension-free distortion of quasiconformal mappings and rigidity on annuli},
 pdfsubject={Problems 1 and 4 of The Free Quasiworld},
 pdfkeywords={Maximal dilatation, linear dilatation, quasihyperbolic distance, quasisymmetry, spherical isoperimetry}}

\title{Dimension-free distortion of quasiconformal mappings\\
and rigidity on annuli}
\author{ Bian Yao Kai$^1$,  Cui  Xin Yu$^2$\\[0.6em]
\small $^1$School of Mathematical Sciences, East China Normal University, Shanghai 200241, China\\
\small $^2$School of Science, Zhejiang Sci-Tech University, Hangzhou 310018, China\\
[0.3em]
\footnotesize E-mail:  \href{bianyaokai0322@163.com}{bianyaokai0322@163.com};
\href{mailto:Cuixinyu0727@163.com}{Cuixinyu0727@163.com}.}
\date{}

\begin{document}
\maketitle

\begin{abstract}
Let $f$ be a quasiconformal map between domains in $\R^n$ with
maximal dilatation at most $K^{n-1}$. On every proper subdomain,
the restriction of $f$ and its inverse have a common modulus of
continuity $C_K\max\{t^{1/K},t\}$ in the quasihyperbolic metrics.
On concentric $q$-subballs the sharp exponents for quasisymmetry
are $1/K$ and $K$, and the optimal dimension-free coefficient
has order $(1-q)^{-3K}$ as $q\uparrow1$. These results answer
Problems~1 and~4 in \Vaisala's \emph{The Free Quasiworld} in the
affirmative. For maps of linear dilatation at most $K$, we also
characterize equality in a spherical volume comparison on a single
annulus.
\end{abstract}

\begin{frontmatterinfo}
\noindent\textbf{Keywords.}\enspace Maximal dilatation, linear dilatation, quasihyperbolic distance, quasisymmetry, spherical isoperimetry.
\par\smallskip
\noindent\textbf{MSC (2020).}\enspace Primary 30C65. Secondary 30L10, 49Q20.
\end{frontmatterinfo}

\section{Introduction}\label{sec:intro}

Two classical distortion theorems for quasiconformal mappings in
$\R^n$ involve the dimension $n$. Gehring and Osgood~\cite[Theorem~3]{GO}
estimated the distortion of quasihyperbolic distances, and
\Vaisala{}~\cite[Theorem~2.4]{embedding} established local
quasisymmetry. In \emph{The Free Quasiworld},
\Vaisala{}~\cite[\S13.2]{free} asked whether both estimates can be
made independent of $n$ for a fixed bound on the linear dilatation.

Let $G$ and $G'$ be domains in $\R^n$, $n\ge2$, and let $K\ge1$.
Following \Vaisala{}~\cite[\S1.1]{free}, we call a homeomorphism
$f\colon G\to G'$ $K$-quasiconformal if its linear dilatation satisfies
\begin{equation}\label{H}
 H(x,f)=\limsup_{r\downarrow0}
 \frac{\max_{|y-x|=r}|f(y)-f(x)|}
      {\min_{|y-x|=r}|f(y)-f(x)|}
 \le K\qquad(x\in G).
\end{equation}
We write $fx=f(x)$. For a proper domain $D\subsetneq\R^n$, let
$\delta_D(x)=\dist(x,\partial D)$. The quasihyperbolic distance
between $x,y\in D$ is
\[
 k_D(x,y)=\inf_\gamma\int_\gamma\frac{|dz|}{\delta_D(z)},
\]
where the infimum is taken over all rectifiable paths joining $x$
to $y$ in $D$. A \emph{control function} is an increasing
homeomorphism of $[0,\infty)$ onto itself.

We retain \Vaisala's original numbering.

\begin{vaisalaproblem}{1}{Quasihyperbolic distortion}
Let $f\colon G\to G'$ be a $K$-quasiconformal map between proper
domains in $\R^n$. Does there exist a control function $\varphi_K$,
depending only on $K$, such that $f$ is $\varphi_K$-solid, that is,
\[
 \varphi_K^{-1}(k_G(x,y))\le k_{G'}(fx,fy)\le\varphi_K(k_G(x,y))
\]
for all $x,y\in G$?
\end{vaisalaproblem}

\begin{vaisalaproblem}{4}{Local and global quasisymmetry}
Let $f\colon G\to G'$ be $K$-quasiconformal and let
$B(o,R)\subseteq G$. For each $0<q<1$, does there exist a control
function $\eta_{K,q}$, depending only on $K$ and $q$, such that
$f|_{B(o,qR)}$ is $\eta_{K,q}$-quasisymmetric, that is,
\[
 \frac{|fa-fx|}{|fb-fx|}
 \le\eta_{K,q}\left(\frac{|a-x|}{|b-x|}\right)
\]
for all distinct $x,a,b\in B(o,qR)$?
In particular, if $G=G'=\R^n$, is $f$ $\eta_K$-quasisymmetric
with $\eta_K$ depending only on $K$?
\end{vaisalaproblem}

We give affirmative answers to both problems under a weaker
assumption on the maximal dilatation. We also determine the sharp
exponents for local quasisymmetry and the optimal growth rate of
the dimension-free coefficient as $q\uparrow1$.

Denote by $K_O(f)$ and $K_I(f)$ the outer and inner dilatations
of $f$, respectively, and by
$K(f)=\max\{K_O(f),K_I(f)\}$ its maximal dilatation
\cite[Definition~13.1]{lectures}. By~\cite[\S1.1]{free},
condition~\eqref{H} implies
\begin{equation}\label{maximal}
 K(f)\le K^{n-1}.
\end{equation}
For $n\ge3$ and $K>1$, the converse fails. Indeed, the linear map
\[
 A=\operatorname{diag}\bigl(K^{-(n-1)/n},1,\ldots,1,K^{(n-1)/n}\bigr)
\]
satisfies $K(A)=K^{n-1}$ and $H(x,A)=K^{2(n-1)/n}>K$ at every point.

For a fixed bound $K(f)\le M$, Anderson, Vamanamurthy and
Vuorinen~\cite[Theorems~5.23 and~6.2]{AVV} obtained dimension-free
estimates for local quasisymmetry and for distances relative to the
boundary. They subsequently proved a dimension-free version of the
Gehring--Osgood theorem~\cite[Theorem~1.12]{AVV88}.
To see the role of the dilatation bound, recall that for a
quasiconformal map $f\colon G\to G'$ between proper domains,
Vuorinen~\cite[Corollary~12.19]{Vu88} gives the estimate
\[
 k_{G'}(fx,fy)
 \le c\max\bigl\{k_G(x,y)^{K_I(f)^{-1/(n-1)}},k_G(x,y)\bigr\},
\]
where $c$ depends only on $K_O(f)$. Under~\eqref{maximal}, the exponent
is at least $1/K$. However, $K_O(f)$ can be as large as $K^{n-1}$,
so this estimate gives no uniform bound for the coefficient as $n$
varies. Our first theorem gives such a bound while retaining the
sharp exponent $\alpha=1/K$.

\begin{theorem}\label{thm:solid}%
\resultmark{Quasihyperbolic distortion}
Let $f\colon G\to G'$ be a quasiconformal map with $K(f)\le K^{n-1}$.
There exists a constant $C_K\ge1$, depending only on $K$, such that
for every domain $D\subseteq G$ with $D\ne\R^n$, we have
$f(D)\ne\R^n$ and
\begin{equation}\label{qhclaim}
 \varphi_K^{-1}(k_D(x,y))\le k_{f(D)}(fx,fy)
 \le\varphi_K(k_D(x,y))\qquad(x,y\in D),
\end{equation}
where $\varphi_K(t)=C_K\max\{t^\alpha,t\}$.
The exponent $\alpha$ at zero is sharp even under~\eqref{H}.
\end{theorem}

Since the same control function works on every proper subdomain
of $G$, the map $f$ is freely $\varphi_K$-quasiconformal in the
sense of \Vaisala{}~\cite[\S4.3]{free}. The existence of a control
function in Problem~4 now follows from
\Vaisala's theorem~\cite[Theorem~7.9, $(1)\Rightarrow(3)$]{free}.
To state the sharp quantitative bounds, put
\[
 \eta_0(t)=\max\{t^\alpha,t^K\},\qquad \gamma_n=2^{1/(n-1)}.
\]
For $0<q<1$, let $\mathcal C_K(q)$ be the infimum of all constants
$C\ge1$ for which $f|_{B(o,qR)}$ is $C\eta_0$-quasisymmetric for
every $n\ge2$, every quasiconformal map $f\colon G\to G'$ satisfying
\eqref{maximal}, and every ball $B(o,R)\subseteq G$.
Define $\mathcal C_K^H(q)$ analogously under~\eqref{H}.
We write $A\asymp_K B$ if $cB\le A\le CB$ for positive constants
$c,C$ depending only on $K$.

\Needspace{14\baselineskip}
\begin{theorem}\label{thm:qs}%
\resultmark{Quasisymmetry on concentric subballs}
Let $f\colon G\to G'$ be a quasiconformal map with $K(f)\le K^{n-1}$.
Suppose that $B(o,R)\subseteq G$ and $0<q<1$.
\begin{enumerate}
\item For all distinct $x,a,b\in B(o,qR)$,
\begin{equation}\label{qsclaim}
 \frac{|fa-fx|}{|fb-fx|}\le
 A_K(1-q)^{-(1+\gamma_n)K}
 \eta_0\left(\frac{|a-x|}{|b-x|}\right),
\end{equation}
where $A_K\ge1$ depends only on $K$. The exponents $1/K$ at zero
and $K$ at infinity are sharp even under~\eqref{H}.
\item The optimal dimension-free coefficients satisfy
\begin{equation}\label{order}
 (1-q)^{-3K}
 \le \mathcal C_K^H(q)
 \le \mathcal C_K(q)
 \le A_K(1-q)^{-3K}
 \qquad(0<q<1).
\end{equation}
\end{enumerate}
\end{theorem}

Since $\gamma_n\le2$, we may take
$\eta_{K,q}(t)=A_K(1-q)^{-3K}\eta_0(t)$ in Problem~4.
When $G=G'=\R^n$, the choice $q=1/2$ gives a global control
function, since any three points lie in $B(0,R/2)$ for some $R>0$.
The radial stretches $z\mapsto |z|^{\beta-1}z$ with $\beta=1/K$
and $\beta=K$ give the sharp exponents at zero and infinity,
respectively.

The growth rate in~\eqref{order} is determined by the planar case.
For each $n\ge3$, the exponent $(1+\gamma_n)K$ in~\eqref{qsclaim}
is strictly less than $3K$. In the plane, the power $3K$ is
necessary even for equilateral triangles. To see how it arises,
consider the conformal map
\[
 h(z)=\left(\frac{1+z}{1-z}\right)^2+\frac13
\]
of the unit disk onto the slit plane $\mathbb C\setminus(-\infty,1/3]$.
Its double pole at $1$ and its simple zeros at $e^{\pm 2\pi i/3}$
form an equilateral triangle. For $0<\rho<1$, take
$a=\rho$, $x=\rho e^{2\pi i/3}$ and $b=\rho e^{-2\pi i/3}$.
The map $f=|h|^{K-1}h$ satisfies~\eqref{H}. As $\rho\uparrow1$,
the double pole and the two simple zeros give
\[
 |fa-fx|\asymp_K(1-\rho)^{-2K},\qquad
 |fb-fx|\asymp_K(1-\rho)^K.
\]
In fact, the calculation in Section~\ref{sub:plane} gives
$|fa-fx|/|fb-fx|\ge(1-\rho)^{-3K}$ for every $0<\rho<1$.
For $\rho<q$ the three points lie in $B(0,q)$ and $|a-x|=|b-x|$.
Letting $\rho\uparrow q$ shows that every control function
valid in Problem~4 satisfies
$\eta_{K,q}(1)\ge(1-q)^{-3K}$ for all $0<q<1$.

Both distortion theorems rest on a spherical volume comparison.
Fix a Euclidean similarity $S$ of $\R^n$ and set
\[
 F=\Pi\circ S\circ f,\qquad
 \Pi(u)=\frac{(2u,|u|^2-1)}{1+|u|^2},
\]
where $\Pi\colon\R^n\to\Sn$ is inverse stereographic projection.
For $\overline B(p,t)\subset G$, let $\theta_p(t)$ be the geodesic
radius of a spherical cap in $\Sn$ having the same volume as
$F(B(p,t))$, and put $T_p(t)=\tan(\theta_p(t)/2)$.
Under~\eqref{maximal}, the spherical isoperimetric inequality implies
that $t^{-1/K}T_p(t)$ is nondecreasing (Lemma~\ref{lem:growth}).
For smooth maps satisfying~\eqref{H}, this comparison appears in
the proof of Kloeckner's Theorem~5.1~\cite{Klo}.

Given a ball $B(p,R)\subseteq G$, we choose $S$ so that $F(p)$
is the south pole and $F(B(p,R))$ omits a point on the equator.
Since the image also omits the north pole, we can bound $T_p(R/4)$
in terms of $K$ alone. Averaging over line segments then converts
the volume comparison into a relative distance estimate with
exponent $1/K$ (Lemma~\ref{lem:center}). For the sharp upper bound
in~\eqref{qsclaim}, we estimate the $n$-energy of a truncated
logarithm on disjoint families of curves near $x$, $a$ and $b$.
The weights $-1/2$, $1$ and $-1/2$ assigned to these points yield
the factor $1+\gamma_n$ in the exponent of $(1-q)^{-1}$.

Under the linear dilatation bound~\eqref{H}, equality in the
volume comparison at two radii determines $F$ on the intervening
annulus.

\begin{theorem}\label{thm:rigid}%
\resultmark{Equality on an annulus}
Let $f\colon G\to G'$ be a homeomorphism satisfying~\eqref{H}.
If $0<r<s$ and $\overline B(p,s)\subset G$, then
\begin{equation}\label{deficit}
 \Delta_p(r,s):=K\log\frac{T_p(s)}{T_p(r)}-\log\frac{s}{r}\ge0.
\end{equation}
Equality holds if and only if there exist $c_0>0$ and $O\in O(n+1)$
such that
\begin{equation}\label{rigid}
 F(p+t\xi)=O\Pi(c_0t^{1/K}\xi)
 \qquad(r<t<s,\ \xi\in\mathbb S^{n-1}).
\end{equation}
\end{theorem}

Proposition~\ref{prop:stability} gives a quantitative form of this
rigidity. The deficit $\Delta_p(r,s)$ controls both the integrated
isoperimetric deficit of the image balls and the weighted mean
square deviation of the stretch tensor from that of the radial model.

For $n\ge3$ and $K>1$, condition~\eqref{maximal} alone does not
imply this rigidity. In Example~\ref{ex:twist} we construct a map
$f(t\xi)=t^{1/K}\Phi(\xi)$ with $K(f)=K^{n-1}$, where $\Phi$ is an
area-preserving diffeomorphism of $\mathbb S^{n-1}$ that is not an
isometry. With $S$ equal to the identity, $\Delta_0(r,s)=0$ for
all $0<r<s$, yet~\eqref{rigid} fails on every such annulus.

In Sections~\ref{sec:volume} and~\ref{sec:center} we prove the
spherical volume comparison and the relative distance estimate,
respectively. Section~\ref{sec:basic} contains the proof of
Theorem~\ref{thm:solid} and establishes the sharp exponents in
Theorem~\ref{thm:qs}. We prove the bounds for the quasisymmetry
coefficient in Section~\ref{sec:sharp}. Section~\ref{sec:rigidity}
is devoted to Theorem~\ref{thm:rigid} and its quantitative form.

\section{Spherical volume comparison and the isoperimetric deficit}\label{sec:volume}

Throughout Sections~\ref{sec:volume}--\ref{sec:sharp}, we assume that
$f\colon G\to G'$ is a quasiconformal map satisfying~\eqref{maximal}.
In this section we combine a perimeter estimate for the images of balls
with the spherical isoperimetric inequality to show that
$t^{-1/K}T_p(t)$ is nondecreasing and to bound the integrated
isoperimetric deficit by $\Delta_p(r,s)$.

\subsection{Maximal and linear dilatation}\label{subsec:analytic}

The modulus inequalities pass to subdomains, and taking the inverse
interchanges the inner and outer dilatations. Hence, by~\cite[Definition~13.1 and Theorem~13.2]{lectures},
\[
 K((f|_D)^{-1})=K(f|_D)\le K(f)
 \qquad\text{for every subdomain }D\subseteq G.
\]

We write $J$ for the absolute Jacobian and $\|\cdot\|$ for the
operator norm. Both $f$ and $f^{-1}$ belong to $W^{1,n}_{\mathrm{loc}}$,
are differentiable almost everywhere, have the Lusin $N$ property
and satisfy the change-of-variables formula. Their absolute Jacobians
are positive almost everywhere~\cite[Corollaries~32.2 and~32.4,
Theorems~33.2 and~33.3]{lectures}. By the analytic characterization
of the dilatations~\cite[Theorem~34.4]{lectures},
\[
 K_O(f)=\operatorname*{ess\,sup}_{x\in G}\frac{\|Df(x)\|^n}{J_f(x)},
 \qquad
 K_I(f)=\operatorname*{ess\,sup}_{x\in G}J_f(x)\|(Df(x))^{-1}\|^n.
\]
For later use, we recall how the linear dilatation bound~\eqref{H}
implies~\eqref{maximal}. A homeomorphism satisfying~\eqref{H} is
quasiconformal by~\cite[Theorem~34.1]{lectures}. At a point $x$ where
$Df(x)$ exists and $J_f(x)>0$, let $s_1\le\cdots\le s_n$ be the
singular values of $Df(x)$. Differentiability gives
$f(x+r\xi)-f(x)=rDf(x)\xi+o(r)$ uniformly for $|\xi|=1$, so
$H(x,f)=s_n/s_1$. Thus~\eqref{H} gives
\[
 \frac{\|Df(x)\|^n}{J_f(x)}
 =\prod_{j=1}^{n-1}\frac{s_n}{s_j}\le K^{n-1},
 \qquad
 J_f(x)\|(Df(x))^{-1}\|^n
 =\prod_{j=2}^n\frac{s_j}{s_1}\le K^{n-1}.
\]
Taking essential suprema yields~\eqref{maximal}. The bound is sharp,
since $\operatorname{diag}(K,1,\ldots,1)$ has linear dilatation $K$
and outer dilatation $K^{n-1}$.

Now let $g$ be the restriction of either $f$ or $f^{-1}$ to a
subdomain $\Omega$ of its domain. By~\eqref{maximal},
$K(g)=K(g^{-1})\le K^{n-1}$. In particular,
\begin{equation}\label{analytic}
 \|Dg\|^n\le K^{n-1}J_g\qquad\text{almost everywhere in }\Omega.
\end{equation}
The corresponding estimate holds for $g^{-1}$ on $g(\Omega)$.
Fix a Euclidean similarity $S$ and put $F=\Pi\circ S\circ g$.
Since $\Pi\circ S$ is conformal, we have
\begin{equation}\label{distort}
 \|DF\|^n\le K^{n-1}J_F,\qquad
 \|D(F^{-1})\|^n\le K^{n-1}J_{F^{-1}}
\end{equation}
almost everywhere in $\Omega$ and $F(\Omega)$, respectively, with
respect to the round metric on $\Sn$. Both $F$ and $F^{-1}$ inherit
the Lusin $N$ property. In particular, the preimage under $F$ of
the set where $F^{-1}$ fails to be differentiable has measure zero.
The chain rule therefore gives
\[
 D(F^{-1})(Fz)=(DF(z))^{-1},\qquad J_{F^{-1}}(Fz)J_F(z)=1
 \quad\text{for almost every }z\in\Omega.
\]

\subsection{Perimeter of the image of a ball}

Let $\omega_n$ be the volume of the Euclidean unit ball, set
$\sigma_{n-1}=n\omega_n$ and denote round volume on $\Sn$ by $\sigma$.
Fix $p\in\Omega$. For $t>0$ with $\overline B(p,t)\subset\Omega$,
put $U_t=F(B(p,t))$ and $S_t=\partial B(p,t)$. As in the introduction,
we define $\theta_p(t)$ by
\begin{equation}\label{volume}
 V_p(t)=\sigma(U_t)=\int_{B(p,t)}J_F(z)\dd z
 =\sigma_{n-1}\int_0^{\theta_p(t)}\sin^{n-1}v\dd v
\end{equation}
and set $T_p(t)=\tan(\theta_p(t)/2)$. We use~\eqref{deficit} to
define $\Delta_p(r,s)$ for this choice of $F$.

We suppress the subscript $p$ when the center is fixed. Since $U_t$
is nonempty and open and $\overline{U_t}=F(\overline B(p,t))$
misses the north pole, $0<\theta(t)<\pi$. By polar integration,
$V$ is locally absolutely continuous and
\[
 V'(t)=\int_{S_t}J_F\dd S
 \quad\text{for almost every }t,
\]
where $\dd S$ denotes Euclidean surface measure. The derivative of
the cap volume with respect to its radius is positive on $(0,\pi)$.
Hence $\theta$ and $\log T$ are locally absolutely continuous.

For a measurable set $U\subseteq\Sn$, its perimeter is
\[
 P_{S^n}(U)=\sup_{|X|\le1}\int_U\Div_{\Sn}X\dd\sigma,
\]
where the supremum is over smooth tangent vector fields on $\Sn$.
Since the sets $U_t$ are nested,
\[
 \|\mathbf1_{U_t}-\mathbf1_{U_s}\|_{L^1(\sigma)}=|V(t)-V(s)|.
\]
Thus $t\mapsto P_{S^n}(U_t)$ is lower semicontinuous as a supremum
of continuous functions.

\begin{lemma}\label{lem:perim}
Put $\nu=(n-1)/n$ and $e(z)=(z-p)/|z-p|$ for $z\ne p$.
For almost every $t>0$ with $\overline B(p,t)\subset\Omega$,
\begin{equation}\label{perim}
 \begin{aligned}
 P_{S^n}(U_t)
 &\le \int_{S_t}J_F(z)\,|DF(z)^{-T}e(z)|\dd S(z)\\
 &\le K^\nu\int_{S_t}J_F^\nu\dd S
 \le (KV'(t))^\nu(\sigma_{n-1}t^{n-1})^{1/n},
 \end{aligned}
\end{equation}
where $DF(z)^{-T}=\big(D(F^{-1})(Fz)\big)^*\colon
\R^n\to T_{Fz}\Sn$ is the adjoint of the inverse differential.
\end{lemma}

\begin{proof}
Fix $t$ and choose $h>0$ so that $\overline B(p,t+h)\subset\Omega$.
On $F(\Omega)$ set
\[
 u_h(y)=\min\{1,\max\{0,(t+h-|F^{-1}(y)-p|)/h\}\}
\]
and extend $u_h$ by zero to $\Sn$. Since $F^{-1}$ belongs to
$W^{1,n}_{\mathrm{loc}}$ and $u_h$ has compact support in $F(\Omega)$,
we have $u_h\in W^{1,n}(\Sn)$. Moreover,
$\mathbf1_{U_t}\le u_h\le\mathbf1_{U_{t+h}}$, so
\[
 \|u_h-\mathbf1_{U_t}\|_{L^1(\sigma)}
 \le V(t+h)-V(t)\longrightarrow0\qquad(h\downarrow0).
\]
For every smooth tangent vector field $X$ with $|X|\le1$,
integration by parts gives
\[
 \int_{U_t}\Div_{\Sn}X\dd\sigma
 =-\lim_{h\downarrow0}\int_{\Sn}\langle\nabla_{\Sn}u_h,X\rangle\dd\sigma
 \le\liminf_{h\downarrow0}\int_{\Sn}|\nabla_{\Sn}u_h|\dd\sigma.
\]
Taking the supremum over $X$ gives the same upper bound for
$P_{S^n}(U_t)$.

For almost every $z$ with $t<|z-p|<t+h$, the chain rule gives
\[
 \nabla_{\Sn}u_h(Fz)=-h^{-1}DF(z)^{-T}e(z).
\]
The gradient vanishes almost everywhere outside the image of this
shell, since $F(S_t)$ and $F(S_{t+h})$ have zero $\sigma$-measure
by the $N$ property of $F$. Changing variables, we obtain
\begin{equation}\label{shell}
 \int_{\Sn}|\nabla_{\Sn}u_h|\dd\sigma
 =\frac1h\int_{t<|z-p|<t+h}
 J_F(z)|DF(z)^{-T}e(z)|\dd z.
\end{equation}
By~\eqref{distort} and the identity $J_{F^{-1}}(Fz)J_F(z)=1$,
\[
 J_F(z)|DF(z)^{-T}e(z)|
 \le J_F(z)\|D(F^{-1})(Fz)\|
 \le K^\nu J_F(z)^\nu
\]
almost everywhere. Thus the integrand in~\eqref{shell} is locally
integrable, with value zero assigned on the exceptional null set.

By polar integration, the right-hand side of~\eqref{shell} is the
average over $(t,t+h)$ of the locally integrable function
\[
 \tau\longmapsto\int_{S_\tau}J_F(z)|DF(z)^{-T}e(z)|\dd S(z).
\]
The Lebesgue differentiation theorem now gives the first inequality
in~\eqref{perim} for almost every $t$. The pointwise estimate above
holds almost everywhere on $S_t$ for almost every $t$, giving the
second inequality. Finally, H\"older's inequality gives
\[
 \int_{S_t}J_F^\nu\dd S
 \le\left(\int_{S_t}J_F\dd S\right)^\nu
       \left(\int_{S_t}1\dd S\right)^{1/n}
 =V'(t)^\nu(\sigma_{n-1}t^{n-1})^{1/n}.\qedhere
\]
\end{proof}

\subsection{Growth of the cap radius}

For smooth diffeomorphisms satisfying~\eqref{H}, the first estimate
in~\eqref{growth} follows from inequality~(7) in the proof of
Kloeckner's Theorem~5.1~\cite{Klo} by taking $\rho=0$, $\kappa=1$
and $Q=K$. Only the subsequent area estimate requires that the
image have at most the volume of a hemisphere. We derive the
volume comparison under~\eqref{maximal} and keep track of the
isoperimetric deficit.

By the spherical isoperimetric inequality~\cite{sphere,Fusco},
\[
 \mathcal I(t):=\frac{P_{S^n}(U_t)}
 {\sigma_{n-1}\sin^{n-1}\theta(t)}\ge1.
\]
When $\theta(t)>\pi/2$, one can apply the inequality to the
complement of $U_t$, which has the same perimeter and comparison
radius $\pi-\theta(t)$. Since the denominator is continuous and
positive, $\mathcal I$ is lower semicontinuous.

\begin{lemma}\label{lem:growth}
If $0<r\le s$ and $\overline B(p,s)\subset\Omega$, then
\begin{equation}\label{growth}
 T_p(r)\le(r/s)^{1/K}T_p(s),\qquad
 \left(\frac{V_p(r)}{\omega_n}\right)^{1/n}
 \le\theta_p(r)\le2T_p(r).
\end{equation}
Moreover,
\begin{equation}\label{intdef}
 \int_r^s\big(\mathcal I(t)^{n/(n-1)}-1\big)\frac{\dd t}{t}
 \le \Delta_p(r,s).
\end{equation}
\end{lemma}

\begin{proof}
Using the definition of $\mathcal I(t)$ in~\eqref{perim}, raising
both sides to the power $n/(n-1)$ and cancelling the common factor
$\sigma_{n-1}^{1/(n-1)}$, we obtain
\[
 \mathcal I(t)^{n/(n-1)}\sigma_{n-1}\sin^n\theta(t)
 \le KtV'(t)
\]
for almost every $t$. By~\eqref{volume},
$V'(t)=\sigma_{n-1}\sin^{n-1}\theta(t)\,\theta'(t)$ almost everywhere.
Since $(\log\tan(v/2))'=1/\sin v$, we obtain
\begin{equation}\label{loggrowth}
 1\le\mathcal I(t)^{n/(n-1)}
 \le Kt\frac{\theta'(t)}{\sin\theta(t)}
 =Kt\frac{\mathrm d}{\mathrm dt}\log T(t)
 \quad\text{for almost every }t.
\end{equation}
Subtracting $1$ and integrating against $\dd t/t$ gives
\[
 0\le\int_r^s\big(\mathcal I(t)^{n/(n-1)}-1\big)\frac{\dd t}{t}
 \le K\log\frac{T_p(s)}{T_p(r)}-\log\frac{s}{r}
 =\Delta_p(r,s).
\]
This proves~\eqref{intdef} and the first inequality in~\eqref{growth}.
The remaining bounds follow from
\[
 V_p(r)\le \sigma_{n-1}\int_0^{\theta_p(r)}v^{n-1}\dd v
 =\omega_n\theta_p(r)^n,\qquad
 \theta_p(r)=2\arctan T_p(r)\le2T_p(r).\qedhere
\]
\end{proof}

Suppose that $0<r<s$ and $\Delta_p(r,s)=0$. By~\eqref{growth},
$t^{-1/K}T_p(t)$ is nondecreasing and has equal values at $r$ and $s$.
It is therefore constant on $[r,s]$. By~\eqref{intdef},
$\mathcal I(t)=1$ for almost every $t\in(r,s)$. Since $\mathcal I$
is lower semicontinuous and bounded below by $1$, it follows that
$\mathcal I(t)=1$ for every $t\in[r,s]$.

\section{From spherical volume to pointwise estimates}\label{sec:center}

As in Section~\ref{sec:volume}, let $g$ be the restriction of $f$ or
$f^{-1}$ to a subdomain $\Omega$, and put $F=\Pi\circ S\circ g$ for a
Euclidean similarity $S$. We first estimate the chordal distance
between two image points in terms of the volumes of two image balls.
We then use two omitted points to bound $T_x(R/4)$ independently of
the dimension. A suitable choice of $S$ gives the relative distance
estimate in Lemma~\ref{lem:center}.

\subsection{Averaging over a common ball}\label{subsec:common}

We use chordal distance on $\Sn$. Since the round metric is induced
by the Euclidean metric, the operator norm of $DF$ is unchanged
when we regard $F$ as a map into $\R^{n+1}$.

\begin{lemma}\label{averages}
Suppose that $\overline B(z_i,s)\subset\Omega$ for $i=1,2$.
If $|z_1-z_2|\le s$, then
\begin{equation}\label{avg}
 |F(z_1)-F(z_2)|\le 8K^2\max_{i=1,2}T_{z_i}(s).
\end{equation}
\end{lemma}

\begin{proof}
Let $W=B((z_1+z_2)/2,s/2)$. For either $z=z_1$ or $z=z_2$,
\[
 |w-z|<\frac{s}{2}+\frac{|z_1-z_2|}{2}\le s
 \qquad(w\in W).
\]
Fix one such $z$ and put $W_t=z+t(W-z)$ for $0<t\le1$. Then
\[
 W_t\subset B(z,ts),\qquad |W_t|=\omega_n(ts/2)^n.
\]
For $0<\ep<1$, we claim that
\begin{equation}\label{rays}
 \fint_W |F(w)-F(z+\ep(w-z))|\dd w
 \le s\int_\ep^1\left(\fint_{W_t}\|DF(v)\|^n\dd v\right)^{1/n}\dd t.
\end{equation}
For smooth maps into $\R^{n+1}$, integration along the segments
from $z+\ep(w-z)$ to $w$ gives
\[
 \begin{aligned}
 \fint_W |F(w)-F(z+\ep(w-z))|\dd w
 &\le s\int_\ep^1\fint_W\|DF(z+t(w-z))\|\dd w\dd t\\
 &=s\int_\ep^1\fint_{W_t}\|DF(v)\|\dd v\dd t.
 \end{aligned}
\]
H\"older's inequality on $W_t$ gives~\eqref{rays}.

For the general case, mollify $F$ componentwise in a neighborhood
of $\overline B(z,s)$. The resulting maps $F_j$ converge uniformly
to $F$ on $\overline B(z,s)$, and $DF_j\to DF$ in $L^n(B(z,s))$.
For fixed $\ep>0$, the right-hand sides of~\eqref{rays} for $F_j$
and $F$ differ by at most
\[
 s|W_\ep|^{-1/n}
 \left(\int_{B(z,s)}\|DF_j-DF\|^n\dd v\right)^{1/n},
\]
by the triangle inequality in $L^n$ and the bound
$|W_t|\ge |W_\ep|$ for $\ep\le t\le1$. Passing to the limit
as $j\to\infty$ proves~\eqref{rays}.

By~\eqref{distort}, the inclusion $W_t\subset B(z,ts)$ and
Lemma~\ref{lem:growth},
\begin{equation}\label{eq:scaled-energy}
 \begin{aligned}
 s\left(\fint_{W_t}\|DF(v)\|^n\dd v\right)^{1/n}
 &\le s\left(\frac{K^{n-1}V_z(ts)}{\omega_n(ts/2)^n}\right)^{1/n}\\
 &\le\frac{2K}{t}\left(\frac{V_z(ts)}{\omega_n}\right)^{1/n}
 \le\frac{4K}{t}T_z(ts)
 \le4K\,t^{\alpha-1}T_z(s).
 \end{aligned}
\end{equation}
Substitute~\eqref{eq:scaled-energy} into~\eqref{rays} and let
$\ep\downarrow0$. Since $F(z+\ep(w-z))\to F(z)$ uniformly for
$w\in W$ and $\alpha=1/K$, we obtain
\[
 \fint_W|F(w)-F(z)|\dd w
 \le4K T_z(s)\int_0^1t^{\alpha-1}\dd t
 =4K^2T_z(s).
\]
Averaging the triangle inequality over the same ball $W$ gives
\[
 |F(z_1)-F(z_2)|
 \le4K^2\big(T_{z_1}(s)+T_{z_2}(s)\big),
\]
which proves~\eqref{avg}.
\end{proof}

\subsection{Two omitted points}\label{subsec:omit}

By~\eqref{growth}, a bound for $T_x(R/4)$ controls $T_x(r)$ for
all $0<r\le R/4$. The next lemma gives such a bound whenever the
image omits two sufficiently separated points.

\begin{lemma}\label{omit}
Suppose that $B(x,R)\subseteq\Omega$. If $\Sn\setminus F(B(x,R))$
contains two points at chordal distance at least $\sqrt2$ from
each other, then
\begin{equation}\label{eq:omitted}
 T_x(R/4)\le128K^2.
\end{equation}
\end{lemma}

\begin{proof}
Put $A=T_x(R/4)$ and $s=R/4$. For each $z\in\partial B(x,R/2)$,
the open balls $B(z,s)$ and $B(x,s)$ are disjoint, since
$|z-x|=2s$. Both closed balls lie in $B(x,R)$
(Figure~\ref{fig:caps}). By injectivity of $F$,
\[
 V_z(s)\le\sigma(\Sn)-V_x(s).
\]
The complement of a cap of radius $\theta$ has the same volume
as a cap of radius $\pi-\theta$. Hence
\begin{equation}\label{eq:reciprocal}
 \theta_z(s)\le\pi-\theta_x(s),\qquad
 T_z(s)\le\cot\frac{\theta_x(s)}2=\frac1A.
\end{equation}

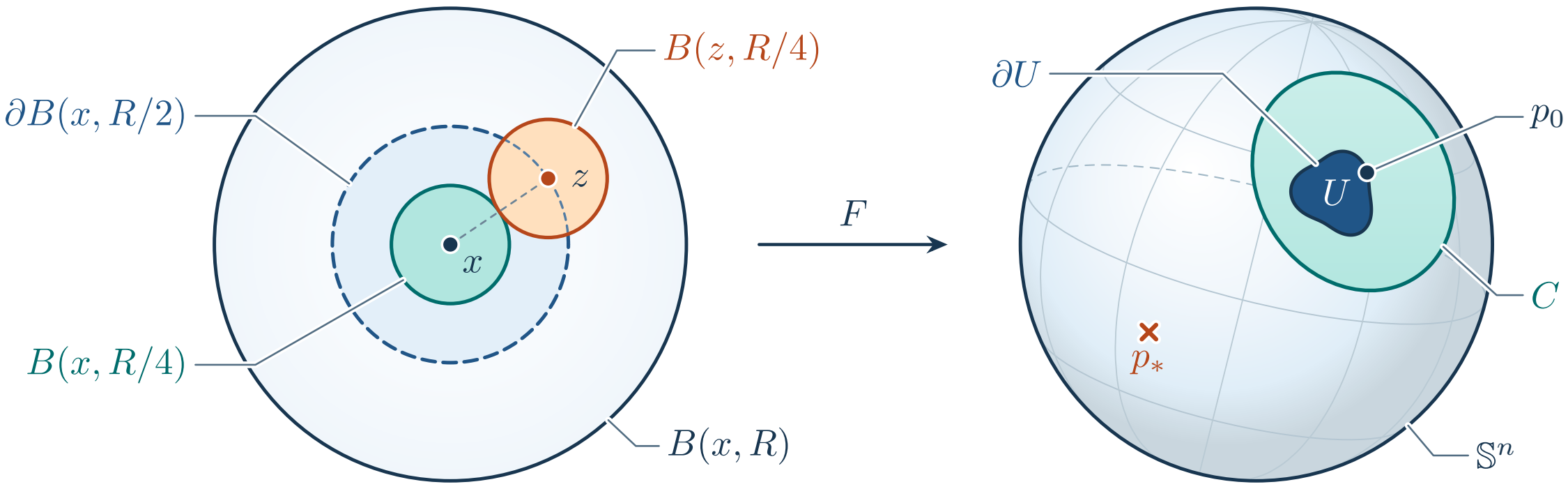
\begin{figure}[htbp]
\centering
\begin{tikzpicture}[geometry plate]
\def\ballR{2.24}
\coordinate (X) at (0,0);
\coordinate (Z) at (34:1.12);
\shade[inner color=white,outer color=GeoFog] (X) circle (\ballR);
\fill[GeoIce!58] (X) circle (1.12);
\draw[GeoInk,line width=.92pt] (X) circle (\ballR);
\draw[GeoBlue,dash pattern=on 3.6pt off 2.1pt,line width=.96pt] (X) circle (1.12);
\draw[GeoSea,fill=GeoSurf,line width=.96pt] (X) circle (.56);
\fill[GeoSand] (Z) circle (.56);
\begin{scope}
 \clip (Z) circle (.56);
 \draw[GeoBlue!77,line width=.64pt,dash pattern=on 1.8pt off 1.55pt] (X) circle (1.12);
\end{scope}
\draw[GeoRust,line width=.96pt] (Z) circle (.56);
\draw[GeoRule!85,line width=.52pt,dash pattern=on 1.6pt off 1.7pt] (X)--(Z);
\node[geo dot=GeoInk] at (X) {};
\node[below right=1.1pt] at (X) {$x$};
\node[geo dot=GeoRust] at (Z) {};
\node[right=4pt] at (Z) {$z$};
\draw[geo lead] (149:1.12)--(-1.85,1.22)--(-2.42,1.22)
  node[left,text=GeoBlue] {$\partial B(x,R/2)$};
\draw[geo lead] (217:.56)--(-1.85,-1.14)--(-2.42,-1.14)
  node[left,text=GeoSea] {$B(x,R/4)$};
\draw[geo lead] ($(Z)+(63:.56)$)--(1.58,1.84)--(1.94,1.84)
  node[right,text=GeoRust] {$B(z,R/4)$};
\draw[geo lead] (-48:\ballR)--(1.76,-1.91)--(1.98,-1.91)
  node[right] {$B(x,R)$};
\draw[map arrow] (2.93,0)--(4.72,0) node[midway,above=3pt] {$F$};
\begin{scope}[shift={(7.65,0)}]
 \pgfdeclareradialshading{capglobe}{\pgfpoint{-7bp}{8bp}}{%
 color(0bp)=(white);color(12bp)=(GeoFog);color(20bp)=(GeoIce!64);
 color(25bp)=(GeoGrid!46);color(50bp)=(GeoGrid!46)}
 \shade[shading=capglobe] (0,0) circle (\ballR);
 \begin{scope}[rotate=-14]
  \clip (0,0) circle (\ballR);
  \foreach \lat in {-36,0,36}{
   \pgfmathsetmacro{\horizon}{acos(-tan(\lat)*tan(14))}
   \pgfmathsetmacro{\ycut}{\ballR*sin(\lat)*cos(14)}
   \pgfmathsetmacro{\xrad}{\ballR*cos(\lat)}
   \pgfmathsetmacro{\yrad}{\xrad*sin(14)}
   \draw[GeoGrid!64,line width=.36pt] ({-\xrad*sin(\horizon)},{\ycut-\yrad*cos(\horizon)})
   arc[start angle={-90-\horizon},end angle={-90+\horizon},x radius=\xrad,y radius=\yrad];
  }
  \draw[GeoGrid!80,line width=.4pt,dash pattern=on 2.4pt off 2pt]
   (-\ballR,0) arc[start angle=180,end angle=0,x radius=\ballR,y radius={\ballR*sin(14)}];
  \foreach \lon in {-62,-31,0,31,62}{
   \pgfmathsetmacro{\south}{-atan(cos(\lon)/tan(14))}
   \draw[GeoGrid!60,line width=.34pt] plot[smooth,domain=0:180,samples=23,variable=\v]
    ({\ballR*sin(\lon)*cos(\v+\south)},
     {\ballR*(sin(\v+\south)*cos(14)-cos(\v+\south)*cos(\lon)*sin(14))});
  }
 \end{scope}
 \draw[GeoInk,line width=.92pt] (0,0) circle (\ballR);
 \begin{scope}[rotate=33]
  \pgfmathsetmacro{\capx}{\ballR*.875*sin(34)}
  \pgfmathsetmacro{\capb}{\ballR*sqrt(15)/8}
  \pgfmathsetmacro{\capa}{\capb*cos(34)}
  \coordinate (P) at ({\ballR*sin(34)},0);
  \coordinate (Clabel) at ({\capx+\capa*cos(-65)},{\capb*sin(-65)});
  \draw[GeoSea,top color=GeoSurf!65,bottom color=GeoSurf,line width=1pt]
     (\capx,0) ellipse [x radius=\capa,y radius=\capb];
  \def\capang#1{(10+1.4*sin(3*#1)-.2*sin(2*#1))}
  \draw[draw=GeoInk,fill=GeoBlue,line width=.9pt]
    plot[smooth cycle,domain=0:355,samples=72,variable=\v] ({\ballR*(sin(24)*cos(\capang{\v})+cos(24)*sin(\capang{\v})*cos(\v))},
               {\ballR*sin(\capang{\v})*sin(\v)});
  \coordinate (Ulabel) at ({\ballR*(sin(24)*cos(\capang{92})+cos(24)*sin(\capang{92})*cos(92))},
               {\ballR*sin(\capang{92})*sin(92)});
  \node[white,inner sep=0pt] at ({\ballR*sin(24)},0) {$U$};
 \end{scope}
 \draw[geo lead] (Ulabel)--(-.32,1.62)--(-1.96,1.62)
  node[left,text=GeoBlue] {$\partial U$};
 \draw[geo lead] (P)--(2.27,1.21)--(2.53,1.21) node[right] {$p_0$};
 \node[geo dot=GeoInk] at (P) {};
 \draw[geo lead] (Clabel)--(2.28,-.48)--(2.53,-.48) node[right,text=GeoSea] {$C$};
 \draw[geo lead] (-50:\ballR)--(1.68,-2)--(2.01,-2) node[right] {$\Sn$};
 \begin{scope}[shift={(-1.02,-.83)}]
  \draw[GeoRust,preaction={draw=white,line width=2.7pt},line width=1.18pt]
     (-.068,-.068)--(.068,.068) (-.068,.068)--(.068,-.068);
  \node[below=3pt,text=GeoRust] {$p_*$};
 \end{scope}
\end{scope}
\end{tikzpicture}
\caption{The open balls $B(x,R/4)$ and $B(z,R/4)$ in Lemma~\ref{omit}
are disjoint and their boundaries are tangent. On the right, the
cap $C$ contains $\partial U$, where $U=F(B(x,R/2))$. The omitted
point $p_*$ lies in the connected complement of $C$, so $U\subseteq C$.}
\label{fig:caps}
\end{figure}

Put $U=F(B(x,R/2))$. Since $F$ is a homeomorphism onto an open
subset of $\Sn$ and $\overline B(x,R/2)$ is compactly contained
in $\Omega$, we have
\[
 \overline U=F(\overline B(x,R/2)),\qquad
 \partial U=F(\partial B(x,R/2)),
\]
where the boundary of $U$ is taken in $\Sn$. As $n\ge2$, any two
points of $\partial B(x,R/2)$ can be joined on that sphere by a
great circle arc of length at most $\pi R/2$. Divide the arc into
eight equal parts. Consecutive division points are at distance at
most $\pi R/16<R/4=s$. Applying Lemma~\ref{averages}
and~\eqref{eq:reciprocal} to each pair gives
\[
 \diam\partial U\le 8\cdot\frac{8K^2}{A}=\frac{64K^2}{A}.
\]
Suppose that $A>128K^2$. Then $\diam\partial U<1/2$.
Fix $p_0\in\partial U$ and put
\[
 C=\{p\in\Sn:|p-p_0|<1/2\}.
\]
Thus $\partial U\subset C$. Since $\diam C\le1<\sqrt2$,
at least one of the two omitted points lies in $\Sn\setminus C$.
This closed cap is connected and disjoint from $\partial U$.
It contains a point outside $U$, so it lies entirely outside $U$.
Consequently $U\subseteq C$.

The geodesic radius of $C$ is $2\arcsin(1/4)<\pi/2$, whereas
$A>1$ implies $\theta_x(R/4)>\pi/2$. We obtain the contradiction
\[
 \tfrac12\sigma(\Sn)<V_x(R/4)\le\sigma(U)
 \le\sigma(C)<\tfrac12\sigma(\Sn).\qedhere
\]
\end{proof}

\subsection{A relative distance estimate at the center}\label{subsec:center}

For the rest of the paper, set
\begin{equation}\label{constants}
 c=1024K^4\,8^\alpha,\qquad \tau=(2c)^{-K}.
\end{equation}
Then $\tau<1/8$ and $c\tau^\alpha=1/2$.

\begin{lemma}\label{lem:center}
Suppose that $B(x,R)\subseteq\Omega$ and $b'\in\R^n\setminus g(B(x,R))$.
If $|y-x|\le\tau R$, then
\begin{equation}\label{center}
 \frac{|g(y)-g(x)|}{|b'-g(x)|}
 \le c\left(\frac{|y-x|}{R}\right)^\alpha.
\end{equation}
\end{lemma}

\begin{proof}
Choose $S(u)=(u-g(x))/|b'-g(x)|$ and put $F=\Pi\circ S\circ g$.
Then $F(x)$ is the south pole, and $F(B(x,R))$ omits the north pole
$N$ and the point $P=\Pi(S(b'))$. Since $|S(b')|=1$, the point $P$
lies on the equator and $|N-P|=\sqrt2$. Lemma~\ref{omit} gives
$T_x(R/4)\le128K^2$.

The case $y=x$ is immediate. Put $r=|y-x|>0$. Since
$2r\le2\tau R<R/4$, both $\overline B(x,r)$ and $\overline B(y,r)$
lie in $B(x,R/4)$. The inclusion $B(y,r)\subseteq B(x,2r)$ and
the monotonicity of cap volume with respect to radius give
\[
 \max\{T_x(r),T_y(r)\}\le T_x(2r)
 \le (8r/R)^\alpha T_x(R/4),
\]
where the last inequality follows from~\eqref{growth}.
Applying Lemma~\ref{averages} with $s=r$, we obtain
\[
 d:=|F(y)-F(x)|\le 8K^2\cdot128K^2(8r/R)^\alpha
 =c(r/R)^\alpha\le\tfrac12.
\]
By the formula for inverse stereographic projection,
\[
 d=\frac{2|S(g(y))|}{\sqrt{1+|S(g(y))|^2}},\qquad
 \frac{|g(y)-g(x)|}{|b'-g(x)|}
 =\frac{d}{\sqrt{4-d^2}}\le d.
\]
This proves~\eqref{center}.
\end{proof}

Suppose that $D\subseteq G$ and $D'=f(D)$ are both proper domains
in $\R^n$. For $x,y\in D$, put
\[
 \rho=\frac{|x-y|}{\delta_D(x)},\qquad
 \rho'=\frac{|fx-fy|}{\delta_{D'}(fx)}.
\]
Then
\begin{equation}\label{eq:two-sided}
 (\rho/c)^K\le\rho'\le c\rho^\alpha\qquad(0\le\rho\le\tau).
\end{equation}
Indeed, if $\rho\le\tau$, apply Lemma~\ref{lem:center} to $f|_D$
with $R=\delta_D(x)$. Since $f(B(x,R))\subseteq D'$, every
$b'\in\partial D'$ is an omitted point. Thus
\[
 |fx-fy|\le c\rho^\alpha|b'-fx|\qquad(b'\in\partial D').
\]
Taking the infimum over $b'$ gives the upper bound.
If $\rho'\le\tau$, the same bound for $(f|_D)^{-1}$ gives
$\rho\le c(\rho')^\alpha$, hence $\rho'\ge(\rho/c)^K$.
If $\rho'>\tau$, then $(\rho/c)^K\le\rho\le\tau<\rho'$.

\section{Quasihyperbolic distance and local quasisymmetry}\label{sec:basic}

We prove Theorem~\ref{thm:solid} by combining the local estimate
\eqref{eq:two-sided} with subdivision of paths. We then apply
Lemma~\ref{lem:center} to $f$ and its inverse to obtain the
exponents $1/K$ and $K$ in the quasisymmetry estimate.
Section~\ref{sec:sharp} determines the sharp order of the
coefficient as $q\uparrow1$.

\subsection{Quasihyperbolic distance on arbitrary subdomains}\label{subsec:solid}

Let $D\subsetneq\R^n$ be a domain and let $x,y\in D$.
With $\rho=|x-y|/\delta_D(x)$, we have
\begin{equation}\label{element}
 \log(1+\rho)\le k_D(x,y),\qquad
 k_D(x,y)\le-\log(1-\rho)\quad\text{if }\rho<1.
\end{equation}
Indeed, along any rectifiable path $\gamma\colon[0,\ell]\to D$
from $x$ to $y$ parametrized by arclength, the $1$-Lipschitz
property of $\delta_D$ gives $\delta_D(\gamma(s))\le\delta_D(x)+s$.
Thus the quasihyperbolic length of $\gamma$ satisfies
\[
 \ell_k(\gamma):=\int_\gamma\frac{|dz|}{\delta_D(z)}
 \ge\int_0^\ell\frac{\dd s}{\delta_D(x)+s}
 \ge\log(1+\rho).
\]
Taking the infimum over $\gamma$ gives the lower bound for all $x,y$.
If $\rho<1$, then $[x,y]\subset B(x,\delta_D(x))$, and integration
along this segment gives
\[
 k_D(x,y)\le\int_0^{|x-y|}\frac{\dd s}{\delta_D(x)-s}
 =-\log(1-\rho).
\]

\begin{proof}[Proof of Theorem~\ref{thm:solid}]
Let $D\subseteq G$ be a proper domain in $\R^n$ and put $D'=f(D)$.
Suppose that $D'=\R^n$. Fix $b\in\R^n\setminus D$ and distinct
$x,y\in D$. For every $R\ge |fy-fx|/\tau$, apply
Lemma~\ref{lem:center} to $(f|_D)^{-1}$ on $B(fx,R)$ with omitted
point $b$. This gives
\[
 0<\frac{|y-x|}{|b-x|}
 \le c\left(\frac{|fy-fx|}{R}\right)^\alpha,
\]
a contradiction as $R\to\infty$. Hence $D'$ is a proper domain.

For $x,y\in D$, put $t=k_D(x,y)$ and $t_0=\log(1+\tau)$.
Suppose first that $t\le t_0$. By~\eqref{element} and convexity
of the exponential function,
\[
 \rho=\frac{|x-y|}{\delta_D(x)}
 \le e^t-1\le\frac{t}{t_0}(e^{t_0}-1)
 =\tau\frac{t}{t_0}\le\tau.
\]
By~\eqref{constants}, $c\tau^\alpha=1/2$. Hence the upper bound
in~\eqref{eq:two-sided} gives
\begin{equation}\label{eq:relative}
 \rho'=\frac{|fx-fy|}{\delta_{D'}(fx)}
 \le c\rho^\alpha
 \le\frac12\left(\frac{t}{t_0}\right)^\alpha.
\end{equation}
By convexity, $-\log(1-u)\le 2u\log 2$ for $0\le u\le1/2$.
Applying~\eqref{element} in $D'$ yields
\begin{equation}\label{short}
 k_{D'}(fx,fy)\le-\log(1-\rho')
 \le(\log 2)\left(\frac{t}{t_0}\right)^\alpha\le\log 2.
\end{equation}
Suppose now that $t>t_0$. Let $\gamma$ be any rectifiable path in
$D$ from $x$ to $y$. Divide $\gamma$ into
$m=\lceil\ell_k(\gamma)/t_0\rceil$ subarcs of equal quasihyperbolic
length, with division points $x=x_0,x_1,\ldots,x_m=y$.
Since $k_D(x_{j-1},x_j)\le t_0$ and $\ell_k(\gamma)\ge t>t_0$,
the triangle inequality and~\eqref{short} give
\[
 k_{D'}(fx,fy)\le\sum_{j=1}^m k_{D'}(fx_{j-1},fx_j)
 \le m\log 2\le\frac{2\log 2}{t_0}\,\ell_k(\gamma).
\]
Taking the infimum over $\gamma$ gives $k_{D'}(fx,fy)\le(2\log 2)t/t_0$.
Since $0<t_0<1$ and $\alpha\le1$, we have $t_0^\alpha\ge t_0$.
Combining the two estimates, we obtain
\[
 k_{D'}(fx,fy)\le\varphi_K(t),\qquad
 \varphi_K(t)=C_K\max\{t^\alpha,t\},\qquad
 C_K=\frac{2\log 2}{\log(1+\tau)}.
\]
Since $K((f|_D)^{-1})=K(f|_D)\le K^{n-1}$, we may apply this
estimate to $(f|_D)^{-1}$ with the same $C_K$. Thus
$k_D(x,y)\le\varphi_K(k_{D'}(fx,fy))$, which gives the lower
bound in~\eqref{qhclaim}.

To prove sharpness, consider the radial stretches
\begin{equation}\label{eq:radial}
 f_\beta(0)=0,\qquad f_\beta(z)=|z|^{\beta-1}z\quad(z\ne0),
 \qquad \beta>0.
\end{equation}
Each $f_\beta$ is a homeomorphism of $\R^n$ onto itself with
inverse $f_{1/\beta}$. At the origin, $H(0,f_\beta)=1$.
At $z\ne0$ the radial and tangential stretches are
$\beta|z|^{\beta-1}$ and $|z|^{\beta-1}$, respectively. Hence
$H(z,f_\beta)=\max\{\beta,1/\beta\}$ for $z\ne0$, and the formulas
in Section~\ref{subsec:analytic} give
\[
 K_O(f_\beta)=\frac{\max\{1,\beta\}^n}{\beta},\qquad
 K_I(f_\beta)=\frac{\beta}{\min\{1,\beta\}^n}.
\]
For $\beta=\alpha$ and $\beta=K$, these maps satisfy~\eqref{H}
and have maximal dilatation $K^{n-1}$.

Let $B=B(0,1)$ and $0<r<1$. Apply the lower bound
in~\eqref{element} with $x=re_1$, $y=0$ and the upper bound with
the points interchanged. By symmetry of $k_B$,
\[
 \log\left(1+\frac{r}{1-r}\right)
 \le k_B(0,re_1)\le-\log(1-r).
\]
The two bounds coincide. Since $f_\alpha(B)=B$, we obtain
\[
 \lim_{r\downarrow0}
 \frac{k_B(f_\alpha(0),f_\alpha(re_1))}{k_B(0,re_1)^\alpha}
 =\lim_{r\downarrow0}
 \frac{-\log(1-r^\alpha)}{(-\log(1-r))^\alpha}=1.
\]
Thus the exponent $\alpha$ in~\eqref{qhclaim} cannot be increased
at zero, even under~\eqref{H}.
\end{proof}

\subsection{Quasisymmetry on a fixed subball}\label{subsec:fixed}

The following estimate gives both sharp exponents for each fixed
$q$. We will use the case $q=1/2$ in Section~\ref{sec:sharp}.

\begin{lemma}\label{lem:fixed}
Suppose that $f$ satisfies~\eqref{maximal}, $B(o,R)\subseteq G$
and $0<q<1$.
For all distinct $x,a,b\in B(o,qR)$,
\begin{equation}\label{fixed}
 \frac{|fa-fx|}{|fb-fx|}
 \le L_{K,q}\,\eta_0\left(\frac{|a-x|}{|b-x|}\right),
 \qquad
 L_{K,q}=\tau^{-1-\alpha}\left(\frac{2}{1-q}\right)^{2C_K+\alpha},
\end{equation}
where $C_K=2\log 2/\log(1+\tau)$ and
$\eta_0(t)=\max\{t^\alpha,t^K\}$.
\end{lemma}

\begin{proof}
Put $D=B(o,R)$ and $D'=f(D)$. By Theorem~\ref{thm:solid}, $D'$ is
a proper domain. Write
\[
 t=\frac{|a-x|}{|b-x|},\qquad
 t'=\frac{|fa-fx|}{|fb-fx|},\qquad M=\frac{2}{1-q}.
\]
We have $|b-x|\le2qR\le M\delta_D(x)$. Integration along $[x,o]$
and $[o,a]$ gives
\[
 k_D(x,a)\le\log\frac{R}{R-|x-o|}+\log\frac{R}{R-|a-o|}
 \le2\log\frac1{1-q}<2\log M.
\]
Since $2\log M>1$, it follows from~\eqref{element} and
Theorem~\ref{thm:solid} that
\begin{equation}\label{eq:target}
 \log\left(1+\frac{|fa-fx|}{\delta_{D'}(fx)}\right)
 \le k_{D'}(fx,fa)\le\varphi_K(2\log M)=2C_K\log M.
\end{equation}
If $t\le\tau/M$, take $s=|b-x|/M$. Then $B(x,s)\subseteq D$,
$b\notin B(x,s)$ and $|a-x|/s=Mt\le\tau$. Applying
Lemma~\ref{lem:center} to $f|_D$ on $B(x,s)$ with omitted point
$fb$ gives
\begin{equation}\label{eq:smallratio}
 t'\le cM^\alpha t^\alpha.
\end{equation}
If $t'\ge M^{2C_K}/\tau$, take $s'=|fa-fx|/M^{2C_K}$.
By~\eqref{eq:target}, $s'\le\delta_{D'}(fx)$. Thus
$B(fx,s')\subseteq D'$, $fa\notin B(fx,s')$ and
$|fb-fx|/s'=M^{2C_K}/t'\le\tau$. Applying Lemma~\ref{lem:center}
to $(f|_D)^{-1}$ on $B(fx,s')$ with omitted point $a$ gives
\begin{equation}\label{eq:largeratio}
 \frac1t\le c\left(\frac{M^{2C_K}}{t'}\right)^\alpha,
 \qquad\text{hence}\qquad t'\le c^K M^{2C_K}t^K.
\end{equation}
In the remaining case $t>\tau/M$ and $t'<M^{2C_K}/\tau$, so
\[
 t'\le\frac{M^{2C_K}}{\tau}\left(\frac M\tau\right)^\alpha t^\alpha
 =L_{K,q}t^\alpha.
\]
Since $\tau^{-1}=(2c)^K\ge\max\{c,c^K\}$, the coefficients
in~\eqref{eq:smallratio} and~\eqref{eq:largeratio} are also bounded
by $L_{K,q}$. This proves~\eqref{fixed}.
\end{proof}

\subsection{The whole space and sharpness of the two exponents}\label{subsec:powers}

Suppose that $G=\R^n$. Then $G'=\R^n$, since otherwise
Theorem~\ref{thm:solid} applied to $f^{-1}$ on $G'$ would imply
that $G$ is a proper domain. Given distinct $x,a,b\in\R^n$, choose
$R>2\max\{|a-x|,|b-x|\}$. Applying Lemma~\ref{lem:fixed} to
$B(x,R)$ with $q=1/2$ shows that $f$ is
$L_{K,1/2}\eta_0$-quasisymmetric on $\R^n$.

To see that both exponents in Theorem~\ref{thm:qs}\textup{(i)}
are sharp, fix $0<q<1$. For any $t>0$, take
\[
 x=0,\qquad a=\frac{qt}{1+t}e_1,\qquad b=-\frac{q}{1+t}e_1.
\]
These points are distinct and lie in $B(0,q)$. For the radial
stretches in~\eqref{eq:radial},
\[
 \frac{|a-x|}{|b-x|}=t,\qquad
 \frac{|f_\beta(a)-f_\beta(x)|}{|f_\beta(b)-f_\beta(x)|}=t^\beta.
\]
Taking $\beta=\alpha$ and $\beta=K$ shows that every control
function $\eta$ valid for both maps on $B(0,q)$ satisfies
$\eta(t)\ge\eta_0(t)$ for all $t>0$. Thus the exponent $\alpha$
at zero cannot be increased and the exponent $K$ at infinity
cannot be decreased. Both conclusions hold under either~\eqref{H}
or~\eqref{maximal} in every dimension.

\section{Sharp quasisymmetry bounds on concentric subballs}\label{sec:sharp}

We first prove the upper bound in Theorem~\ref{thm:qs} under
\eqref{maximal}. A planar example satisfying~\eqref{H} will then
give the lower bound. By a similarity in the source, we may take
the original ball to be $D=B(0,1)$. Write $qD=B(0,q)$ and put
\[
 \ep=1-q,\qquad \gamma=\gamma_n=2^{1/(n-1)},\qquad p_*=\frac n{n-1}.
\]
For distinct $x,a,b\in D$, write
\[
 A=|a-x|,\qquad B=|b-x|,\qquad d=|fx-fb|,\qquad
 t=\frac AB,\qquad t'=\frac{|fa-fx|}{d}.
\]
For triples in $qD$, our goal is to prove
\begin{equation}\label{eq:target-sharp}
 t'\lesssim_K\ep^{-(1+\gamma)K}\eta_0(t).
\end{equation}
The constants implicit in $\lesssim_K$ and $O_K(1)$ depend only on $K$.

To estimate $\log t'$, we use a truncated logarithm that vanishes
near $x$ and $b$ and takes its maximum near $a$. We compare these
values by averaging along three families of curves. When $A$ and
$B$ differ by a large factor, a fourth family connects the two
scales. The weights $-1/2$, $1$ and $-1/2$ at $x$, $a$ and $b$,
respectively, give the coefficient $(1+\gamma)K$ of $\log(1/\ep)$.

\subsection{Separation of the three points}\label{sub:separate}

It suffices to prove~\eqref{eq:target-sharp} for triples in $D$
satisfying
\begin{equation}\label{ordered}
 \min_{z\in\{x,a,b\}}\delta_D(z)\ge3\ep/4,\qquad
 A,B\ge\ep/4,\qquad |a-b|\ge A,\qquad t'>4.
\end{equation}
We allow the smaller boundary distance $3\ep/4$ because one of
the points may have to be moved outside $qD$.

First suppose that $A<\ep/4$. In this step it suffices to assume
$\delta_D(x)\ge3\ep/4$ and $a,b\in D$. If $B<\ep/4$, apply
Lemma~\ref{lem:fixed} with $q=1/2$ to $B(x,3\ep/4)$. Otherwise
$fb\notin f(B(x,\ep/4))$. Since $\overline B(x,\ep/4)\subset D$,
the segment $[fx,fb]$ meets
$\partial f(B(x,\ep/4))=f(\partial B(x,\ep/4))$.
Choose $w\in\partial B(x,\ep/4)$ with $|fw-fx|\le d$.
As $x,a,w\in B(x,3\ep/8)$, \eqref{fixed} gives
\[
 t'\le\frac{|fa-fx|}{|fw-fx|}
 \le L_{K,1/2}(4A/\ep)^\alpha
 \le L_{K,1/2}(8/\ep)^\alpha t^\alpha,
\]
where we used $B\le2$. This proves~\eqref{eq:target-sharp} since
$(1+\gamma)K\ge\alpha$.

Now let $x,a,b\in qD$ and $B<\ep/4\le A$. Replace $b$ by
\[
 b_*=x+\frac{\ep}{4}\frac{x-a}{A}.
\]
Then $\delta_D(b_*)\ge3\ep/4$ and $|a-b_*|=A+\ep/4$.
Thus the triple $x,a,b_*$ satisfies the first three conditions in~\eqref{ordered}.
Applying~\eqref{fixed} to $x,b_*,b\in B(x,\ep/2)$ gives
\[
 \frac{|fb_*-fx|}{d}\le L_{K,1/2}\left(\frac{\ep}{4B}\right)^K.
\]
The desired estimate for $x,a,b$ follows from that for $x,a,b_*$
by multiplication, since
\[
 \eta_0(4A/\ep)\left(\frac{\ep}{4B}\right)^K=t^K=\eta_0(t).
\]

It remains to consider triples with $A,B\ge\ep/4$ and all three
boundary distances at least $3\ep/4$. Then $t\ge\ep/8$ and
\[
 \ep^{-(1+\gamma)K}\eta_0(t)
 \ge\ep^{-(1+\gamma)K}(\ep/8)^\alpha\ge8^{-\alpha}.
\]
Thus~\eqref{eq:target-sharp} holds whenever $t'\le4$.
If $|a-b|<A$, interchange $x$ and $b$. The new ratios satisfy
\[
 \widetilde t=\frac{|a-b|}{B}<t,\qquad
 \widetilde t'=\frac{|fa-fb|}{d},\qquad t'\le1+\widetilde t'.
\]
If $|a-b|<\ep/4$, the first step applies with center $b$.
Otherwise the new triple satisfies the first three conditions
in~\eqref{ordered}, so only $\widetilde t'>4$ remains to be treated.
In either case, the bound for $\widetilde t'$ gives the bound for
$t'$ by monotonicity of $\eta_0$ and the preceding lower bound
$8^{-\alpha}$. This proves the reduction.

\subsection{A truncated logarithm and its energy}\label{sub:truncation}

For a triple satisfying~\eqref{ordered}, put $U=\log(t'/4)>0$ and define
\[
 v(z)=\max\left\{0,\min\left\{U,\log\frac{|fz-fb|}{2d}\right\}\right\}
 \quad(z\in D\setminus\{b\}),\qquad v(b)=0.
\]
The truncation of $\log(r/(2d))$ to $[0,U]$, extended by zero at
$r=0$, is Lipschitz with constant $1/(2d)$. It is constant on
$[0,2d]$ and $[t'd/2,\infty)$ and has derivative $1/r$ in between.
Thus $v\in W^{1,n}_{\mathrm{loc}}(D)$ and
\[
 |\nabla v(z)|\le\frac{\|Df(z)\|}{|fz-fb|}
 \qquad\text{for almost every }z\text{ with }2d<|fz-fb|<t'd/2.
\]
The two bounding spheres have null preimages by the Lusin $N$
property of $f^{-1}$, so $\nabla v=0$ almost everywhere elsewhere.
By~\eqref{analytic} and a change of variables,
\begin{equation}\label{energy}
 \begin{aligned}
 \int_D|\nabla v|^n\dd z
 &\le K^{n-1}\int_{f(D)\cap\{2d<|y-fb|<t'd/2\}}
              \frac{\dd y}{|y-fb|^n}\\
 &\le K^{n-1}\sigma_{n-1}\int_{2d}^{t'd/2}\frac{\dd r}{r}
 =K^{n-1}\sigma_{n-1}U.
 \end{aligned}
\end{equation}
Here the change of variables follows by exhaustion and monotone
convergence even when $f(D)$ is unbounded. Since $0\le v\le U$
and $D$ is bounded, $v\in C(D)\cap W^{1,n}(D)$.

With $c,\tau$ as in~\eqref{constants}, put
\[
 \kappa=\frac{(4c)^{-K}}8,\qquad r_0=\kappa\ep.
\]
Then $8\kappa\le\tau$, $c(8\kappa)^\alpha=1/4$ and
$\kappa<1/2048$. By~\eqref{ordered} and injectivity, the images of
the balls of radius $\ep/8$ centered at $x,b,a$ omit $fb,fx,fx$,
respectively. Lemma~\ref{lem:center} therefore gives
\[
 |fz-fb|\le5d/4\quad(z\in\overline B(x,r_0)),\qquad
 |fz-fb|\le d/4\quad(z\in\overline B(b,r_0)).
\]
For $z\in\overline B(a,r_0)$, the same lemma gives $|fz-fa|\le t'd/4$.
Since $t'>4$,
\[
 |fz-fb|\ge |fa-fx|-|fz-fa|-d\ge3t'd/4-d\ge t'd/2.
\]
Consequently,
\begin{equation}\label{plateau}
 v|_{\overline B(x,r_0)\cup\overline B(b,r_0)}=0,\qquad
 v|_{\overline B(a,r_0)}=U.
\end{equation}

The next lemma compares values of $v$ at endpoints of different
families of curves at the same scale.

\begin{lemma}\label{lem:bridge}
Let $h,c_1,c_2>0$ and $z,w\in D\setminus\{b\}$. If
\[
 \min\{\delta_D(z),\delta_D(w),|z-b|,|w-b|\}\ge c_1h,
 \qquad |z-w|\le c_2h,
\]
then
\begin{equation}\label{bridge}
 |v(z)-v(w)|\le\varphi_K(4c_2/c_1+\pi).
\end{equation}
\end{lemma}

\begin{proof}
Set $E=D\setminus\{b\}$, a domain since $n\ge2$. The function
$\delta_D(\xi)=1-|\xi|$ is concave, so $\delta_D\ge c_1h$
on $[z,w]$. If the segment enters $B(b,c_1h/4)$, then
$\delta_D(b)\ge3c_1h/4$. Replace the part inside this ball by a
shortest arc on its boundary. Along the arc, $\delta_D\ge c_1h/2$.
In either case we obtain a path of length at most
$(c_2+\pi c_1/4)h$ along which $\delta_E\ge c_1h/4$.
Thus $k_E(z,w)\le4c_2/c_1+\pi$.

Since $fb\in\partial f(E)$, the triangle inequality gives
\[
 \frac{|fz-fb|}{|fw-fb|}\le1+\frac{|fz-fw|}{\delta_{f(E)}(fw)}.
\]
Applying~\eqref{element} in both orders and using the fact that
truncation does not increase differences, we obtain
\[
 |v(z)-v(w)|\le\left|\log\frac{|fz-fb|}{|fw-fb|}\right|
 \le k_{f(E)}(fz,fw)\le\varphi_K(k_E(z,w)),
\]
where the last inequality follows from Theorem~\ref{thm:solid}.
This proves~\eqref{bridge}.
\end{proof}

\subsection{Averages over an inward hemisphere}\label{sub:fan}
Near $\partial D$, some inward rays from $z$ may leave $D$ before
reaching the prescribed outer radius. We contract the polar angle
at both ends of the radial interval. The contraction keeps the
endpoints away from $\partial D$ and adds only an absolute constant
to the logarithmic factor in~\eqref{fan}.

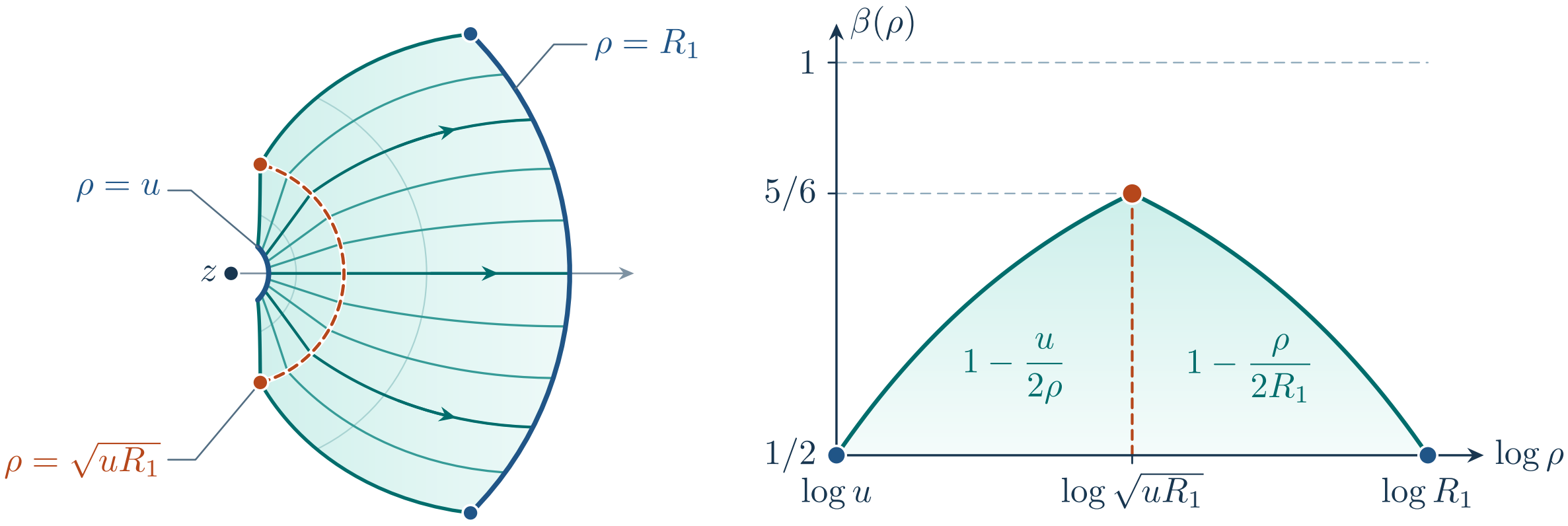
\begin{figure}[htbp]
\centering
\begin{tikzpicture}[geometry plate]
\begin{scope}[x=3.39cm,y=3.39cm]
 \def\fanpath#1{plot[domain=0:1,samples=22,variable=\w]
       ({#1*(1-exp(-\w*ln(3))/2)}:{exp(\w*ln(3))/9})
    -- plot[domain=0:1,samples=26,variable=\w]
       ({#1*(1-exp(\w*ln(3))/6)}:{exp(\w*ln(3))/3})}
 \def\fanback#1{-- plot[domain=1:0,samples=26,variable=\w]
       ({#1*(1-exp(\w*ln(3))/6)}:{exp(\w*ln(3))/3})
    -- plot[domain=1:0,samples=22,variable=\w]
       ({#1*(1-exp(-\w*ln(3))/2)}:{exp(\w*ln(3))/9})}
 \path[left color=GeoSurf!60,right color=GeoSurf!18] \fanpath{90}
   arc[start angle=45,end angle=-45,radius=1] \fanback{-90}
   arc[start angle=-45,end angle=45,radius=1/9] -- cycle;
 \foreach \den in {9,3}{\pgfmathsetmacro{\rad}{sqrt(3)/\den}
    \draw[GeoLine!37,line width=.4pt] ({-90+15*sqrt(3)}:\rad)
      arc[start angle={-90+15*sqrt(3)},end angle={90-15*sqrt(3)},radius=\rad];}
 \draw[GeoRule!75,line width=.52pt,-{Stealth[length=4.35pt,width=3.7pt]}]
      (0,0)--(1.19,0);
 \foreach \angle in {-90,90}{\draw[GeoSea,line width=1pt] \fanpath{\angle};}
 \foreach \angle in {-72,-54,-36,-18,18,36,54,72}{
  \draw[GeoLine!85,line width=.62pt] \fanpath{\angle};}
 \foreach \angle in {-54,54}{
  \draw[GeoSea,line width=.79pt] \fanpath{\angle};
  \draw[GeoSea,line width=.79pt,-{Stealth[length=4.8pt,width=4.2pt]}]
    plot[domain=.62:.79,samples=7,variable=\v] ({\angle*(1-\v/2)}:\v);}
 \draw[GeoSea,line width=.8pt] (1/9,0)--(1,0);
 \draw[GeoSea,line width=.8pt,-{Stealth[length=4.8pt,width=4.2pt]}] (.59,0)--(.79,0);
 \draw[GeoBlue,line width=1.46pt] (-45:1/9) arc[start angle=-45,end angle=45,radius=1/9];
 \draw[GeoBlue,line width=1.38pt] (-45:1) arc[start angle=-45,end angle=45,radius=1];
 \draw[GeoRust,line width=.92pt,dash pattern=on 2.6pt off 1.9pt,
  preaction={draw=white,line width=1.65pt,solid}]
  (-75:1/3) arc[start angle=-75,end angle=75,radius=1/3];
 \draw[fine guide] (44:1/9)--(-.118,.245)--(-.186,.245)
   node[left,text=GeoBlue] {$\rho=u$};
 \draw[fine guide] (-75:1/3)--(-.105,-.55)--(-.186,-.55)
   node[left,text=GeoRust] {$\rho=\sqrt{uR_1}$};
 \draw[fine guide] (33:1)--(.953,.676)--(1.05,.676)
   node[right,text=GeoBlue] {$\rho=R_1$};
 \foreach \sign in {-1,1}{
  \node[geo dot=GeoRust] at ({\sign*75}:1/3) {};
  \node[geo dot=GeoBlue] at ({\sign*45}:1) {};}
 \node[geo dot=GeoInk] at (0,0) {};
 \node[left=1.7pt] at (0,0) {$z$};
\end{scope}
\begin{scope}[shift={(6.06,-1.82)}]
 \def\betal{plot[domain=0:1,samples=42,variable=\w]
       ({2.96*\w},{3.93*(1-exp(-\w*ln(3)))})}
 \def\betar{-- plot[domain=1:0,samples=42,variable=\w]
       ({5.92-2.96*\w},{3.93*(1-exp(-\w*ln(3)))})}
 \path[bottom color=GeoSurf!14,top color=GeoSurf!65] \betal \betar -- cycle;
 \draw[fine grid] (0,3.93)--(5.92,3.93);
 \draw[fine grid] (0,2.62)--(2.96,2.62);
 \draw[GeoRust,line width=.8pt,dash pattern=on 2.6pt off 1.9pt] (2.96,0)--(2.96,2.62);
 \draw[GeoInk,line width=.65pt,-{Stealth[length=4.7pt,width=4.2pt]}]
    (0,-.07)--(0,4.32) node[right=1.7pt] {$\beta(\rho)$};
 \draw[GeoInk,line width=.65pt,-{Stealth[length=4.7pt,width=4.2pt]}]
    (-.07,0)--(6.48,0) node[right=1pt] {$\log\rho$};
 \draw[GeoSea,line width=1.18pt] \betal \betar;
 \node[text=GeoSea] at (1.78,.87) {$1-\dfrac{u}{2\rho}$};
 \node[text=GeoSea] at (4.14,.87) {$1-\dfrac{\rho}{2R_1}$};
 \foreach \y/\lab in {3.93/1,2.62/{5/6},0/{1/2}}{
   \draw[GeoInk,line width=.52pt] (0,\y)--(-.081,\y)
     node[left,inner sep=3.4pt] {$\lab$};}
 \foreach \x/\lab in {0/u,2.96/{\sqrt{uR_1}},5.92/{R_1}}{
   \draw[GeoInk,line width=.52pt] (\x,0)--(\x,-.081)
     node[below,inner sep=2pt,text height=9pt] {$\log\lab$};}
 \node[geo dot=GeoBlue,minimum size=5.35pt] at (0,0) {};
 \node[geo dot=GeoBlue,minimum size=5.35pt] at (5.92,0) {};
 \node[geo dot=GeoRust,minimum size=5.9pt] at (2.96,2.62) {};
\end{scope}
\end{tikzpicture}
\caption{The paths and the angular factor $\beta$ for $n=2$ and $R_1=9u$. The paths join the two thick arcs. The dashed arc corresponds to $\rho=\sqrt{uR_1}$, where $\beta$ attains its maximum $5/6$.}
\label{fig:fan}
\end{figure}

Fix $z\in D$ and $0<u<R_1\le1/32$. Take the polar axis pointing from
$z$ towards the origin, with an arbitrary choice if $z=0$. Parametrize
the closed hemisphere $\Sigma_z$ of inward unit directions by the
polar angle
$0\le\theta\le\pi/2$ and $\zeta\in\mathbb S^{n-2}$. When $n=2$, the
two points of $\mathbb S^0$ distinguish the two sides of the semicircle.
For a direction $\omega$ with these coordinates let $\Theta_\beta$
replace $\theta$ by $\beta\theta$ and leave $\zeta$ fixed.
For $u\le\rho\le R_1$, put
\begin{equation}\label{eq:fanpaths}
 \begin{aligned}
 m(\rho)&=\max\{u/\rho,\rho/R_1\},\qquad \beta(\rho)=1-m(\rho)/2,\\
 Z(\rho,\omega)&=z+\rho\,\Theta_{\beta(\rho)}(\omega).
 \end{aligned}
\end{equation}
Let $E$ be the set swept out by these curves. Since
$\beta(u)=\beta(R_1)=1/2$, the polar angle at each endpoint is at
most $\pi/4$ (Figure~\ref{fig:fan}). We average with respect to the
original directions $\omega\in\Sigma_z$, writing
\[
 v_-=\fint_{\Sigma_z}v(Z(u,\omega))\dd\omega,\qquad
 v_+=\fint_{\Sigma_z}v(Z(R_1,\omega))\dd\omega .
\]

\begin{lemma}\label{lem:fan}
The set $E$ is compactly contained in $D$, and
$\delta_D(Z(\rho,\omega))\ge\rho/2$ for $\rho=u,R_1$. Moreover,
\begin{equation}\label{fan}
 |v_+-v_-|\le
 \left(\frac{2}{\sigma_{n-1}}\int_E|\nabla v|^n\dd y\right)^{1/n}
 \left(\log\frac{R_1}{u}+C_0\right)^{1/p_*},
 \qquad C_0=2+\frac{\pi^2}{8}.
\end{equation}
\end{lemma}

\begin{proof}
If $|z|<1/2$, then $|Z|\le |z|+R_1<1/2+1/32$. If $|z|\ge1/2$, then
\[
 \cos(\beta\theta)\ge\sin(\pi m/4)\ge m/2\ge\rho/(2R_1),
 \qquad
 |Z|^2=|z|^2-2\rho|z|\cos(\beta\theta)+\rho^2\le |z|^2 .
\]
At the endpoints $\beta=1/2$. For $|z|\ge1/2$ and $\rho\le1/32$
we therefore have
\[
 |Z|^2\le |z|^2-\sqrt2\,\rho|z|+\rho^2
 \le (|z|-\rho/2)^2 .
\]
In either case $E$ is compactly contained in $D$ and the endpoint
distances to $\partial D$ are at least $\rho/2$.

Write $w=\log\rho$. Then $|\partial_w\beta|=m/2$ almost everywhere.
By orthogonality of radial and angular derivatives and the inequality
$\sin(\beta\theta)\ge\beta\sin\theta$,
\begin{equation}\label{eq:speed}
 \begin{aligned}
 |\partial_w Z|^2&=\rho^2(1+\theta^2|\partial_w\beta|^2)
 \le \rho^2 h(\rho)^2,\qquad h(\rho)=\sqrt{1+\pi^2m(\rho)^2/16},\\
 j_\beta&=\beta\left(\frac{\sin(\beta\theta)}{\sin\theta}\right)^{n-2}
 \ge\beta^{n-1}.
 \end{aligned}
\end{equation}
Here $j_\beta$ is the angular Jacobian. Since $|Z-z|=\rho$ and
$\beta>0$, the parametrization is one-to-one away from the polar
singularities. On either side of $\rho=\sqrt{uR_1}$ the derivative
of $(w,\theta)\mapsto(\rho,\beta(\rho)\theta)$ is triangular with
determinant $\rho\beta$. The volume element is therefore
$\rho^n j_\beta\dd w\dd\omega$.

Suppose first that $v$ is smooth near $E$. Integrating along each
curve and averaging over the hemisphere of area $\sigma_{n-1}/2$,
we apply H\"older's inequality to the factors
$|\nabla v(Z)|\rho j_\beta^{1/n}$ and $h j_\beta^{-1/n}$. This gives
\[
 \begin{aligned}
 |v_+-v_-|
 &\le\fint_{\Sigma_z}\int_{\log u}^{\log R_1}
    |\nabla v(Z)|\,\rho h\dd w\dd\omega\\
 &\le\left(\frac{2}{\sigma_{n-1}}\int_E |\nabla v|^n\dd y\right)^{1/n}
 \left(\fint_{\Sigma_z}\int_u^{R_1}
       h^{p_*}j_\beta^{-1/(n-1)}\frac{\dd\rho}{\rho}\dd\omega\right)^{1/p_*}.
 \end{aligned}
\]
By \eqref{eq:speed}, $j_\beta^{-1/(n-1)}\le1/\beta$.
Since $p_*\le2$ and $\beta\ge1/2$,
\[
 \frac{h^{p_*}}{\beta}-1
 \le\frac{m/2+\pi^2m^2/16}{1-m/2}
 \le m+\pi^2m^2/8 .
\]
Splitting the integrals at $\rho=\sqrt{uR_1}$ gives
\[
 \int_u^{R_1}m\frac{\dd\rho}{\rho}=2(1-\sqrt{u/R_1}),
 \qquad \int_u^{R_1}m^2\frac{\dd\rho}{\rho}=1-u/R_1 .
\]
Together these estimates give
\[
 \int_u^{R_1}\frac{h^{p_*}}{\beta}\,\frac{\dd\rho}{\rho}
 \le\log\frac{R_1}{u}+2+\frac{\pi^2}{8},
\]
which proves~\eqref{fan} for smooth $v$.

In general, since $E$ is compactly contained in $D$ and
$v\in C(D)\cap W^{1,n}(D)$, the mollifications of $v$ converge
uniformly on $E$ and their gradients converge to $\nabla v$
in $L^n(E)$. Both endpoint averages and the energy therefore
converge, giving \eqref{fan}.
\end{proof}

\subsection{Distribution of energy among the three points}\label{sub:weights}
\begin{proof}[Proof of \eqref{qsclaim} in Theorem~\ref{thm:qs}\textup{(i)}]
By Section~\ref{sub:separate}, we may assume \eqref{ordered}. Put
$S=\min\{A,B\}$ and $L=\max\{A,B\}$. Order $a,b$ as $y,z$ so that
\[
 |x-y|=S,\qquad |x-z|=L,\qquad |y-z|\ge\max\{S,L/2\}.
\]
Indeed, $|a-b|\ge A\ge S$ and, if $B>A$,
$|a-b|\ge\max\{A,B-A\}\ge B/2$.

We assign weight $1$ to $a$ and split the weight $-1$ equally
between $x$ and $b$. For fixed $\lambda_x+\lambda_b=-1$, this
choice minimizes $|\lambda_x|^{p_*}+|\lambda_b|^{p_*}$ by strict
convexity. Thus we take
\[
 \lambda_a=1,\qquad\lambda_x=\lambda_b=-1/2.
\]
The weights sum to zero, and~\eqref{plateau} gives
$\lambda_xv(x)+\lambda_yv(y)+\lambda_zv(z)=U$.

For the $i$th family of curves of the form \eqref{eq:fanpaths},
write $[u_i,R_i]$ for its radial interval, $E_i$ for the set
swept out and $v_{i,-},v_{i,+}$ for the endpoint averages.
The first three families have centers $x,y,z$ and inner radius
$r_0$. By \eqref{plateau} their inner averages are $v(x),v(y),v(z)$,
respectively. Put
\[
 (\lambda_1,\lambda_2,\lambda_3)=(\lambda_x,\lambda_y,\lambda_z),\qquad
 M_K=\varphi_K(4\cdot130\cdot128+\pi).
\]
Since $r_0\le\ep/2048$ and $\ep/4\le S\le L\le2$, we have
$r_0<S/64\le L/64\le1/32$. We distinguish two cases according
to whether the interval $[2S,L/64]$ has positive length.

\smallskip\noindent
\textit{Case 1.} $L\le128S$.
Use $[r_0,S/64]$ for all three families. Their swept sets are
pairwise disjoint since the centers are at least $S$ apart.
The outer endpoints lie at distance at least $S/128$ from
$\partial D$ by Lemma~\ref{lem:fan} and at least $S/64$ from $b$.
Any two such endpoints are at distance at most
$L+S+2S/64<130S$ from one another.

Apply Lemma~\ref{lem:bridge} with $h=S$, $c_1=1/128$ and $c_2=130$.
Integrating against the product of the normalized area measures
on the two initial hemispheres gives $|v_{i,+}-v_{j,+}|\le M_K$.
Since $\sum_{i=1}^3\lambda_i=0$ and $\sum_{i=1}^3|\lambda_i|=2$,
subtracting $v_{1,+}$ from each outer average gives
\begin{equation}\label{eq:sum3}
 \left|U-\sum_{i=1}^3\lambda_i(v_{i,-}-v_{i,+})\right|
 =\left|\sum_{i=1}^3\lambda_i(v_{i,+}-v_{1,+})\right|\le 2M_K .
\end{equation}

\smallskip\noindent
\textit{Case 2.} $L>128S$.
To compare the averages at scales $S$ and $L$, we add a fourth
family centered at $x$. Its weight is the sum of the
weights at $x$ and $y$. We use the following intervals and weights.
\begin{equation}\label{eq:four}
 \renewcommand{\arraystretch}{1.14}
 \begin{array}{c|c|c|c}
 i&\text{Center}&[u_i,R_i]&\lambda_i\\ \hline
 1&x&[r_0,S/64]&\lambda_x\\
 2&y&[r_0,S/64]&\lambda_y\\
 3&z&[r_0,L/64]&\lambda_z\\
 4&x&[2S,L/64]&\lambda_x+\lambda_y=-\lambda_z
 \end{array}
\end{equation}
Since $2S<L/64\le1/32$, Lemma~\ref{lem:fan} applies to all four
families. The sets $E_1,E_2$ are disjoint and lie in $B(x,2S)$,
which $E_4$ avoids. Also $E_1,E_2,E_4\subset B(x,L/32)$, so all
three are disjoint from $E_3$.

At scale $S$ compare the outer endpoints of the first two families
with the inner endpoints of the fourth. At scale $L$ compare the
outer endpoints of the third and fourth. At either scale $h$,
Lemma~\ref{lem:fan} gives a boundary distance of at least $h/128$.
If $b=y$, the inner and outer endpoints of the fourth family have
distances from $b$ at least $S$ and $L/64-S>L/128$, respectively.
If $b=z$, all of $E_4$ stays at distance at least $63L/64$ from $b$.
For the other three families, each outer endpoint has distance from
$b$ at least the outer radius, since the center is either $b$ or at
least twice that radius away from $b$. At scale $S$ the separation
of the endpoints being compared is at most $S+S/64+2S<4S$, and
at scale $L$ it is at most $L+2L/64<4L$.
Applying Lemma~\ref{lem:bridge} with $c_1=1/128$, $c_2=4$ and
integrating against the corresponding product measures gives
\[
 \max\big\{|v_{1,+}-v_{4,-}|,\ |v_{2,+}-v_{4,-}|,\
                 |v_{3,+}-v_{4,+}|\big\}\le M_K .
\]
Using $\lambda_1+\lambda_2=\lambda_4=-\lambda_3$ and
$\sum_{i=1}^3\lambda_i v_{i,-}=U$, we obtain
\begin{equation}\label{eq:sum4}
 \begin{aligned}
 \left|U-\sum_{i=1}^4\lambda_i(v_{i,-}-v_{i,+})\right|
 &=\left|\sum_{i=1}^2\lambda_i(v_{i,+}-v_{4,-})
       +\lambda_3(v_{3,+}-v_{4,+})\right|\\
 &\le 2M_K .
 \end{aligned}
\end{equation}

We now combine the two cases. Set
\begin{equation}\label{eq:resistance}
 \mathcal R=\gamma\sum_i |\lambda_i|^{p_*}
 \left(\log\frac{R_i}{u_i}+C_0\right).
\end{equation}
Apply \eqref{fan} in \eqref{eq:sum3} or \eqref{eq:sum4}, followed by
H\"older's inequality for the finite sum. Since $2^{p_*/n}=\gamma$ and
the $E_i$ are pairwise disjoint, \eqref{energy} gives
\[
 \begin{aligned}
 U&\le 2M_K+\sum_i |\lambda_i|
    \left(\frac{2}{\sigma_{n-1}}\int_{E_i}|\nabla v|^n\dd y\right)^{1/n}
    \left(\log\frac{R_i}{u_i}+C_0\right)^{1/p_*}\\
 &\le 2M_K+
    \left(\frac{1}{\sigma_{n-1}}\int_D|\nabla v|^n\dd y\right)^{1/n}
    \mathcal R^{1/p_*}
 \le 2M_K+U^{1/n}(K\mathcal R)^{1/p_*}.
 \end{aligned}
\]
By Young's inequality,
\[
 U\le 2M_K+\frac Un+\frac{K\mathcal R}{p_*},
 \qquad\text{so}\qquad U\le K\mathcal R+2p_*M_K.
\]
Since $U=\log(t'/4)$ and $p_*\le2$, we obtain
\begin{equation}\label{res}
 \log t'\le K\mathcal R+4M_K+\log 4.
\end{equation}
The weights in \eqref{eq:resistance} satisfy
\[
 \gamma|\lambda_a|^{p_*}=\gamma,\qquad
 \gamma|\lambda_x|^{p_*}=\gamma|\lambda_b|^{p_*}
 =2^{1/(n-1)-n/(n-1)}=\tfrac12 ,
\]
so the first three families have combined coefficient $1+\gamma$
on $[r_0,S/64]$. When $L>128S$, the additional interval $[S/64,L/64]$
of the third family and the interval $[2S,L/64]$ of the fourth both
have coefficient $\gamma|\lambda_z|^{p_*}$. Hence
\[
 \begin{aligned}
 \mathcal R
 &=(1+\gamma)\left(\log\frac{S}{64r_0}+C_0\right)+\gamma|\lambda_z|^{p_*}
 \begin{cases}
 0,&L\le128S,\\
 2\log(L/S)-\log128+C_0,&L>128S.
 \end{cases}
 \end{aligned}
\]
In Case~1, $\log(L/S)\le\log128$. Since $\gamma\le2$,
$|\lambda_z|\le1$ and $r_0=\kappa\ep$ with $\kappa$ depending only
on $K$, both cases give
\begin{equation}\label{eq:collect}
 \mathcal R=(1+\gamma)\log\frac S\ep
       +2\gamma|\lambda_z|^{p_*}\log\frac LS+O_K(1).
\end{equation}
If $A>B$, then $z=a$, $L/S=t$ and the coefficient of $\log(L/S)$
is $2\gamma$. If $B>A$, then $z=b$, $L/S=1/t$ and the coefficient
is $1$. The logarithm vanishes if $A=B$. Thus
\[
 \mathcal R=
 \begin{cases}
 (1+\gamma)\log(A/\ep)+(\gamma-1)\log t+O_K(1),&t\ge1,\\
 (1+\gamma)\log(B/\ep)+\gamma\log t+O_K(1),&0<t\le1 .
 \end{cases}
\]
For $t\ge1$, we have $(\gamma-1)K\log t\le K\log t$ since
$\gamma\le2$. For $t\le1$, the sign of $\log t$ and the inequality
$\gamma K\ge\alpha$ give $\gamma K\log t\le\alpha\log t$. Since
$A,B\le2$, substitution into~\eqref{res} yields
\[
 t'\lesssim_K\ep^{-(1+\gamma)K}
 \begin{cases}t^K,& t\ge1,\\t^\alpha,&0<t\le1.\end{cases}
\]
The reduction in Section~\ref{sub:separate} now gives~\eqref{qsclaim}
for every triple in $qD$.
\end{proof}

\subsection{A planar lower bound}\label{sub:plane}

\begin{proof}[Proof of Theorem~\ref{thm:qs}\textup{(ii)}]
Since~\eqref{H} implies~\eqref{maximal} and $\gamma_n\le2$,
\eqref{qsclaim} gives
\[
 \mathcal C_K^H(q)\le\mathcal C_K(q)\le A_K(1-q)^{-3K}.
\]
We show that equilateral triangles in the plane give
$\mathcal C_K^H(q)\ge(1-q)^{-3K}$ for every $0<q<1$.
Varying the angle of the triangle will give a larger asymptotic
lower bound for the coefficient.

Take $G=D$, the unit disk in $\mathbb C$. Fix $2\pi/3\le\theta<\pi$
and put $\zeta=e^{i\theta}$ and $u=\theta/2$. Define
\begin{equation}\label{eq:slit}
 h(z)=\left(\frac{1+z}{1-z}\right)^2+\cot^2u,
 \qquad f(z)=|h(z)|^{K-1}h(z).
\end{equation}
The fractional linear map $(1+z)/(1-z)$ takes $D$ onto the right
half-plane. Squaring maps this half-plane conformally onto
$\mathbb C\setminus(-\infty,0]$. Thus $h$ maps $D$ conformally
onto $\mathbb C\setminus(-\infty,\cot^2u]$, which omits zero.
By~\eqref{eq:radial}, $f=f_K\circ h$ is a homeomorphism of $D$ onto
$f(D)$. The singular values of $Df(z)$ are $|h'(z)|\,|h(z)|^{K-1}$
and $K$ times this number. Hence $H(z,f)=K$ for every $z\in D$
and $K_O(f)=K_I(f)=K$.

For $0<\rho<q$, take
\[
 a=\rho,\qquad x=\rho\zeta,\qquad b=\rho\overline\zeta.
\]
Then $|a-x|=2\rho\sin u$ and $|b-x|=2\rho\sin\theta$, so
\[
 t=\frac{1}{2\cos u}\ge1,\qquad \eta_0(t)=(2\cos u)^{-K}.
\]
Figure~\ref{fig:slit} shows the equilateral case $\theta=2\pi/3$.

\begin{figure}[htbp]
\centering
\begin{tikzpicture}[geometry plate]
\begin{scope}[x=2.12cm,y=2.12cm]
 \shade[inner color=white,outer color=GeoFog] (0,0) circle[radius=1];
 \draw[GeoInk,line width=.94pt] (0,0) circle[radius=1];
 \fill[GeoIce!69] (120:.6)--(240:.6)--(0:.6)--cycle;
 \draw[GeoRule,line width=.64pt,dash pattern=on 3.3pt off 2.1pt]
    (120:.6)--(240:.6)--(0:.6)--cycle;
 \foreach \ang/\colour in {120/GeoSea,240/GeoBlue,0/GeoRust}{
   \draw[\colour,line width=1.02pt] (0,0)--(\ang:1);
   \draw[\colour,geo flow] (\ang:.68)--(\ang:.88);
   \node[geo dot=\colour,minimum size=5.25pt] at (\ang:.6) {};
   \node[geo ring=\colour,minimum size=4.6pt] at (\ang:1) {};}
 \node[geo dot=GeoInk] at (0,0) {};
 \node[below right=1.2pt] at (0,0) {$0$};
 \node[above=4pt,text=GeoRust] at (0:.6) {$a$};
 \node[left=3.3pt,text=GeoSea] at (120:.6) {$x$};
 \node[left=3.3pt,text=GeoBlue] at (240:.6) {$b$};
 \node[above left=1.5pt,text=GeoSea] at (120:1) {$\zeta$};
 \node[below left=1.5pt,text=GeoBlue] at (240:1) {$\overline{\zeta}$};
 \node[right=2.2pt,text=GeoRust] at (0:1) {$1$};
 \node at (45:.77) {$D$};
\end{scope}
\draw[map arrow] (2.99,0)--(4.2,0) node[midway,above=3pt] {$h$};
\begin{scope}[shift={(6.16,0)},x=3.95cm,y=3.95cm]
 \def\slitX#1{(1/3+((1-#1*#1)^2-3*#1*#1)/((1+#1+#1*#1)^2))}
 \def\slitY#1{(2*sqrt(3)*#1*(1-#1*#1)/((1+#1+#1*#1)^2))}
 \def\slitpath#1#2#3{plot[domain=#2:#3,samples=48,smooth,variable=\v]
     ({\slitX{\v}},{#1*\slitY{\v}})}
 \draw[GeoGrid!80,line width=.48pt] (1/3,0)--(4/3,0);
 \begin{scope}
  \clip (-.276,-.030) rectangle (1/3,0);
  \foreach \k in {-9,...,9}{
    \draw[GeoRule!90,line width=.43pt] ({\k/25},0)--++(-.029,-.03);}
 \end{scope}
 \draw[GeoInk,line width=1.17pt,{Stealth[length=4pt,width=4pt]}-]
    (-.306,0)--(1/3,0);
 \foreach \sign/\colour in {1/GeoSea,-1/GeoBlue}{
   \draw[\colour,line width=1.14pt] \slitpath{\sign}{0}{1};
   \draw[\colour,geo flow] \slitpath{\sign}{.105}{.205};
   \draw[\colour,geo flow] \slitpath{\sign}{.725}{.847};
   \node[geo dot=\colour,minimum size=5.2pt] at ({\slitX{.6}},{\sign*\slitY{.6}}) {};}
 \node[geo ring=GeoInk,minimum size=4.9pt] at (0,0) {};
 \node[above left=1.8pt] at (0,0) {$0$};
 \node[geo ring=GeoInk,minimum size=4.2pt] at (1/3,0) {};
 \node[below=3.2pt] at (1/3,0) {$1/3$};
 \node[above left=2.6pt,text=GeoSea] at ({\slitX{.6}},{\slitY{.6}}) {$h(x)$};
 \node[below left=2.6pt,text=GeoBlue] at ({\slitX{.6}},{-\slitY{.6}}) {$h(b)$};
 \draw[GeoRust,line width=1.11pt,-{Stealth[length=5.8pt,width=5pt]}]
    (4/3,0)--(1.96,0) node[midway,above=4pt] {$h(a)\to+\infty$};
 \node[geo dot=GeoInk,minimum size=5.2pt] at (4/3,0) {};
 \node[below right=3pt] at (4/3,0) {$h(0)=\tfrac43$};
\end{scope}
\end{tikzpicture}
\caption{The equilateral triangle for $\theta=2\pi/3$ and the images of the three radii under $h$. Hatching marks the slit $(-\infty,1/3]$. As $\rho\uparrow1$, $h(x)$ and $h(b)$ approach $0$ from opposite sides of the slit, while $h(a)$ tends to $+\infty$ along the real axis.}
\label{fig:slit}
\end{figure}
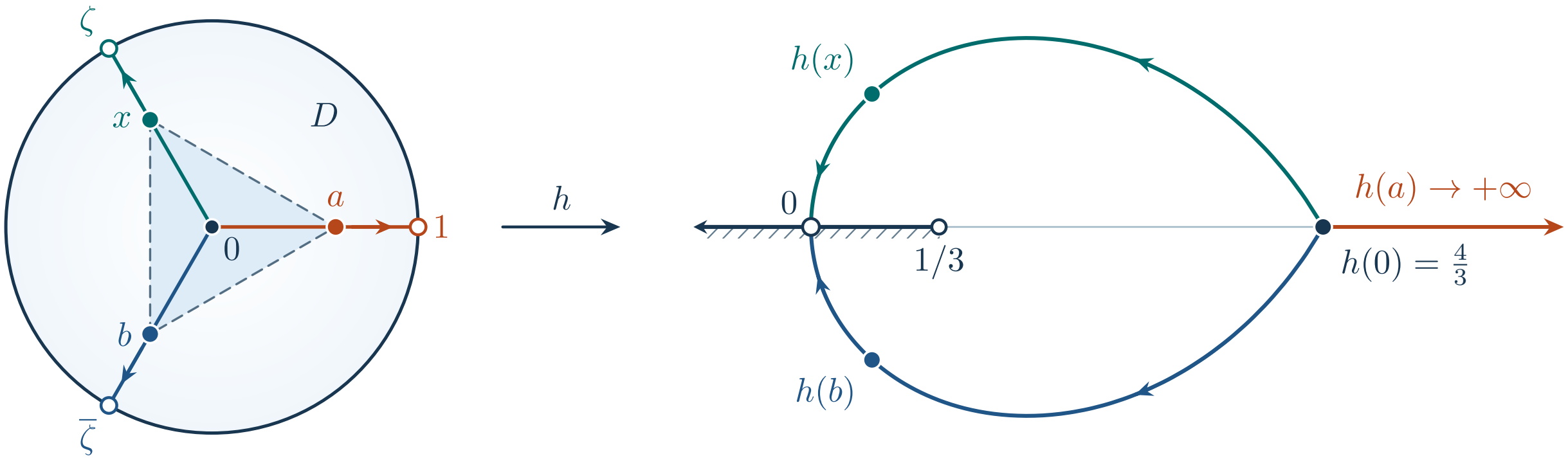

The factorization
\[
 h(z)=\frac{(z-\zeta)(z-\overline\zeta)}
             {\sin^2u\,(1-z)^2}
\]
exhibits the two simple zeros and the double pole. In particular,
\[
 w:=\frac{h(a)}{h(x)}
   =\frac{|1-\rho\zeta|^2(1-\rho\zeta)^2}
          {(1-\rho)^3(1-\rho\zeta^2)}.
\]
Since $h(a)>0$ and $h(b)=\overline{h(x)}$, we have
$fa/fx=|w|^{K-1}w$ and $fb/fx=w/\overline w$.
Injectivity gives $\operatorname{Im}w\ne0$. Consequently,
\[
 t'=\frac{\bigl|\,|w|^{K-1}w-1\bigr|}{|w/\overline w-1|}
    =|w|^K\frac{\bigl|w-|w|^{1-K}\bigr|}{2|\operatorname{Im}w|}.
\]

First let $\theta=2\pi/3$. Then $t=1$ and $\zeta^2=\overline\zeta$,
so
\[
 w=\left(\frac{1-\rho\zeta}{1-\rho}\right)^3,\qquad
 w-1=\frac{3\rho(1-\zeta)(1+\rho\overline\zeta)}{(1-\rho)^3}.
\]
In particular,
\[
 \operatorname{Re}w=1+\frac{9\rho}{2(1-\rho)^2},\qquad
 |\operatorname{Im}w|=\frac{3\sqrt3\,\rho(1+\rho)}{2(1-\rho)^3}.
\]
Since $|w|^{1-K}\le1<\operatorname{Re}w$, we have
$\bigl|w-|w|^{1-K}\bigr|\ge|w-1|$. It follows that
\[
 \begin{aligned}
 t'&\ge |w|^K\frac{|w-1|}{2|\operatorname{Im}w|}\\
   &=\frac{(1+\rho+\rho^2)^{3K/2}}{(1-\rho)^{3K}}
       \frac{\sqrt{1-\rho+\rho^2}}{1+\rho}
    \ge(1-\rho)^{-3K}.
 \end{aligned}
\]
The last inequality follows from $K\ge1$ and
\[
 (1+\rho+\rho^2)^{3/2}\sqrt{1-\rho+\rho^2}
 =(1+\rho+\rho^2)\sqrt{1+\rho^2+\rho^4}\ge1+\rho.
\]
Letting $\rho\uparrow q$ gives $\eta_{K,q}(1)\ge(1-q)^{-3K}$
for every control function valid in Problem~4. Since $\eta_0(1)=1$,
we obtain $\mathcal C_K^H(q)\ge(1-q)^{-3K}$, as claimed in~\eqref{order}.

We now return to an arbitrary fixed $\theta\in[2\pi/3,\pi)$ and
take $\rho=q-(1-q)^2$ for $q$ sufficiently close to $1$.
As $q\uparrow1$, we have $(1-\rho)/(1-q)\to1$ and
\[
 (1-\rho)^3w\longrightarrow
 |1-\zeta|^2\frac{1-\zeta}{1+\zeta}
 =-4i\,\frac{\sin^3u}{\cos u}.
\]
Since this limit is nonzero and purely imaginary,
$|w|\to\infty$ and $\bigl|w-|w|^{1-K}\bigr|/|\operatorname{Im}w|\to1$.
The formula for $t'$ therefore yields
\begin{equation}\label{eq:planarlimit}
 \lim_{q\uparrow1}(1-q)^{3K}\frac{t'}{\eta_0(t)}
 =\frac12\left(\frac{4\sin^3u}{\cos u}\right)^K(2\cos u)^K
 =\frac{(8\sin^3u)^K}{2}.
\end{equation}
For $\theta=2\pi/3$, we have $t=1$, so every family of control
functions valid in Problem~4 satisfies
\[
 \liminf_{q\uparrow1}(1-q)^{3K}\eta_{K,q}(1)
 \ge\frac{(3\sqrt3)^K}{2}.
\]
For each fixed $\theta$, the inequality
$\mathcal C_K^H(q)\ge t'/\eta_0(t)$ and~\eqref{eq:planarlimit} give
\[
 \liminf_{q\uparrow1}(1-q)^{3K}\mathcal C_K^H(q)
 \ge\frac{(8\sin^3u)^K}{2}.
\]
Letting $\theta\uparrow\pi$ in this lower bound and recalling the
upper estimate, we obtain
\begin{equation}\label{eq:liminf}
 \frac{8^K}{2}\le
 \liminf_{q\uparrow1}(1-q)^{3K}\mathcal C_K^H(q)
 \le \limsup_{q\uparrow1}(1-q)^{3K}\mathcal C_K(q)\le A_K.
\end{equation}
Together with Section~\ref{subsec:powers}, this completes the proof
of Theorem~\ref{thm:qs}.
\end{proof}

\begin{remark}\label{rem:fixed-dimension}
For each fixed $n\ge3$ and $K=1$, the optimal coefficient in
dimension $n$ is $(1+q)/(1-q)$ in both classes. Indeed, by
Section~\ref{subsec:analytic}, $Df$ is a similarity almost everywhere.
At points where $Df$ is invertible, the sign of $\det Df$ agrees
with the local degree of $f$, which is constant. After composing
with a reflection if necessary, we may therefore apply Reshetnyak's
Liouville theorem~\cite{Liouville}. Hence $f$ is the restriction of
a M\"obius transformation.

If $f$ is a similarity, then $t'=t$. Otherwise its pole $p$ satisfies
$|p|\ge1$. Writing $f$ as an inversion centered at $p$ followed by a
similarity and using the distance formula for inversion, we obtain
\[
 \frac{t'}t=\frac{|b-p|}{|a-p|}
 \le\frac{|p|+q}{|p|-q}\le\frac{1+q}{1-q}.
\]
Conversely, take $G=D$, $p=e_1$ and $f(z)=(z-p)/|z-p|^2$.
For $x=0$, $a=\rho e_1$ and $b=-\rho e_1$ with $0<\rho<q$, we have
$t=1$ and $t'=(1+\rho)/(1-\rho)$. Letting $\rho\uparrow q$ gives
the required lower bound.
\end{remark}

\section{The growth deficit and rigidity on an annulus}\label{sec:rigidity}

Fix $0<r<s$ with $\overline B(p,s)\subset G$, and put
$F=\Pi\circ S\circ f$ for a Euclidean similarity $S$.
Under~\eqref{maximal}, equality $\Delta_p(r,s)=0$ implies that
$U_t=F(B(p,t))$ has the same perimeter as a cap of the same volume
for every $t\in[r,s]$, by Section~\ref{sec:volume}. We show that
the sets $U_t$ are concentric caps and that, in polar coordinates
about their common center, the angular part of $F$ is independent
of the radius. Under~\eqref{H}, the deficit also controls the
deviation of the stretch tensor from that of the radial model.

\subsection{A weighted mean square estimate for the stretch tensor}

Write $\theta=\theta_p$, $T=T_p$, $V=V_p$ and $S_t=\partial B(p,t)$.
We use the normalized surface average
\[
 \avg{g}=\fint_{S_t}g\dd S
 =\frac{1}{\sigma_{n-1}t^{n-1}}\int_{S_t}g\dd S.
\]
For $z=p+te$ with $|e|=1$, put
\[
 \begin{aligned}
 b_t&=\frac{\sin\theta(t)}{t},&
 \mathcal I(t)&=\frac{P_{S^n}(U_t)}{\sigma_{n-1}\sin^{n-1}\theta(t)},\\
 Q(z)&=\frac{KJ_F(z)}{b_t^n},&
 L(z)&=(DF(z)^*DF(z))^{1/2}.
 \end{aligned}
\]
The positive factor $L$ in the polar decomposition of $DF$ is the
stretch tensor. Set $B_e=I-(1-\alpha)e\otimes e$, where $e\otimes e$
is the orthogonal projection onto $\R e$. Thus $B_e e=\alpha e$ and
$B_e$ acts as the identity on $e^\perp$.
We write $\|A\|_{\hs}^2=\operatorname{tr}(A^*A)$, so that
$\|A\|_{\hs}^2/n$ is the mean of $|Av|^2$ over an orthonormal basis.
We set the weighted error below equal to zero where $DF$ is undefined
or singular. By Section~\ref{subsec:analytic} and polar integration,
this exceptional set has surface measure zero on almost every $S_t$.

\begin{proposition}\label{prop:stability}
Under the hypotheses of Theorem~\ref{thm:rigid},
\begin{equation}\label{stability}
 \int_r^s\left[
 \frac{n}{n-1}\big(\mathcal I(t)-1\big)
 +\frac{1}{(K+\sqrt2)^2}\avg{
 Q^{1-2/n}\frac{\|L/b_t-B_e\|_{\hs}^2}{n}}
 \right]\frac{\dd t}{t}
 \le\Delta_p(r,s).
\end{equation}
\end{proposition}

\begin{proof}
We first use only~\eqref{maximal}. Put $\nu=(n-1)/n$ and define
\[
 \lambda(z)=\frac{J_F(z)^{1/n}}{K^\nu}|DF(z)^{-T}e|,
 \qquad h(t)=Kt(\log T)'(t)
\]
where the indicated derivatives exist and $DF(z)$ is invertible.
By~\eqref{distort} and the inverse differential formula,
$0<\lambda\le1$ almost everywhere. For almost every $t\in(r,s)$,
this bound holds almost everywhere on $S_t$, and~\eqref{volume}
gives
\[
 \avg{Q}=\frac{K V'(t)}{\sigma_{n-1}t^{n-1}b_t^n}
 =\frac{Kt\theta'(t)}{\sin\theta(t)}=h(t).
\]
Since $\lambda Q^\nu=J_F|DF^{-T}e|/b_t^{n-1}$, the spherical
isoperimetric inequality and~\eqref{perim} give
\[
 1\le\mathcal I(t)\le\avg{\lambda Q^\nu}.
\]

Set $\mathcal D=\nu Q+1/n-\lambda Q^\nu$. By concavity,
$Q^\nu\le\nu Q+1/n$. Writing
$\mathcal D=(1-\lambda)(\nu Q+1/n)+\lambda(\nu Q+1/n-Q^\nu)$
and using the preceding average identities, we obtain
\begin{equation}\label{D1}
 \mathcal D\ge\nu Q(1-\lambda),\qquad
 \mathcal I(t)-1+\avg{\mathcal D}\le\nu(h(t)-1).
\end{equation}
Similarly, $Q^{1-2/n}\le(1-2/n)Q+2/n$ gives
\begin{equation}\label{D2}
 \tfrac12 Q(1-Q^{-1/n})^2
 =\tfrac12(Q+Q^{1-2/n})-Q^\nu
 \le\nu Q+1/n-Q^\nu\le\mathcal D.
\end{equation}

We now use~\eqref{H}. Fix a point of differentiability where $DF$
is invertible. Let $s_1$ be the smallest eigenvalue of $L$ and set
$M=L/(Ks_1)$. Since $\Pi\circ S$ is conformal, $DF$ and $Df$ have
the same ratio of largest to smallest singular value. The eigenvalues
of $M$ therefore satisfy
\[
 \alpha=\mu_1\le\mu_2\le\cdots\le\mu_n\le1.
\]
Put $a=(\mu_2\cdots\mu_n)^{1/n}$. Since
$J_F=\det L=(Ks_1)^n\alpha a^n$ and $|DF^{-T}e|=|L^{-1}e|$,
\[
 \frac{L}{b_t}=Q^{1/n}\frac{M}{a},\qquad
 \lambda=a\alpha|M^{-1}e|\le a\le1.
\]
We will show that
\[
 \frac1n\|M/a-B_e\|_{\hs}^2\le K^2(1-\lambda).
\]

The arithmetic--geometric mean inequality for $1,\mu_2,\ldots,\mu_n$
gives
\[
 \sum_{j=2}^n(1-\mu_j)^2
 \le\sum_{j=2}^n(1-\mu_j)\le n(1-a).
\]
For $\alpha\le u\le1$,
$1-\alpha^2/u^2=(u-\alpha)(u+\alpha)/u^2\ge u-\alpha$.
Expanding $e$ in an orthonormal eigenbasis of $M$ thus gives
\[
 \langle Me,e\rangle-\alpha
 \le1-\alpha^2|M^{-1}e|^2
 =1-(\lambda/a)^2\le 2(a-\lambda)/a.
\]
Expanding the squared Hilbert--Schmidt norm, we find
\[
 \begin{aligned}
 \|M-B_e\|_{\hs}^2
 &=\sum_{j=2}^n(1-\mu_j)^2
   +2(1-\alpha)(\langle Me,e\rangle-\alpha)\\
 &\le n(1-a)+4(1-\alpha)(a-\lambda)/a.
 \end{aligned}
\]
Since $\|M\|_{\hs}^2\le\|B_e\|_{\hs}^2=n-1+\alpha^2\le n$,
\[
 \begin{aligned}
 \|M-aB_e\|_{\hs}^2
 &=a\|M-B_e\|_{\hs}^2
   +(1-a)\big(\|M\|_{\hs}^2-a\|B_e\|_{\hs}^2\big)\\
 &\le a\|M-B_e\|_{\hs}^2+n(1-a)^2\\
 &\le n(1-a)+4(1-\alpha)(a-\lambda).
 \end{aligned}
\]
Now $a^n\ge\alpha^{n-1}$. By convexity of $u\mapsto u^{-2/n}$,
\[
 K^2a^2\ge\alpha^{-2/n}
 \ge1+\frac{2(1-\alpha)}n
 \ge\max\left\{1,\frac{4(1-\alpha)}n\right\}.
\]
Dividing by $na^2$ in the preceding norm estimate and using
$(1-a)+(a-\lambda)=1-\lambda$ proves the claim.

Finally, $Q^{-1/n}(L/b_t-B_e)=M/a-B_e+(1-Q^{-1/n})B_e$.
The triangle inequality, \eqref{D1} and~\eqref{D2} give
\[
 \begin{aligned}
 \frac{Q^{1/2-1/n}}{\sqrt n}\|L/b_t-B_e\|_{\hs}
 &\le K\sqrt{Q(1-\lambda)}+\sqrt Q\,|1-Q^{-1/n}|\\
 &\le (K+\sqrt{2\nu})\sqrt{\mathcal D/\nu}.
 \end{aligned}
\]
Squaring and averaging, we see that the expression in brackets
in~\eqref{stability} is bounded above by
\[
 \frac{\mathcal I(t)-1+\avg{\mathcal D}}{\nu}\le h(t)-1.
\]
The absolute continuity of $\log T$ on $[r,s]$ now gives
\[
 \int_r^s(h(t)-1)\frac{\dd t}{t}
 =K\log\frac{T(s)}{T(r)}-\log\frac{s}{r}=\Delta_p(r,s).
 \qedhere
\]
\end{proof}

\subsection{Equality on an annulus}

We first describe what equality determines under the maximal
dilatation bound alone. Write $A=\{z:r<|z-p|<s\}$.

\begin{proposition}\label{prop:angular}
Let $f\colon G\to G'$ be a quasiconformal map satisfying~\eqref{maximal}.
Then $\Delta_p(r,s)=0$ if and only if there exist $c_0>0$,
$O\in O(n+1)$ and an area-preserving bi-Lipschitz homeomorphism
$\Phi$ of $\mathbb S^{n-1}$ onto itself such that
\[
 F(p+t\xi)=O\Pi(c_0t^\alpha\Phi(\xi))
 \qquad(r<t<s,\ \xi\in\mathbb S^{n-1}).
\]
In this case the singular values of the tangential differential
$D\Phi$ lie in $[\alpha,K^{(n-2)/n}]$ almost everywhere.
\end{proposition}

\begin{proof}
Assume $\Delta_p(r,s)=0$. By the conclusion of
Section~\ref{sec:volume}, for some $c_0>0$ we have
\[
 T(t)=c_0t^\alpha,\qquad \mathcal I(t)=1
 \qquad(r\le t\le s).
\]
In the notation of the proof of Proposition~\ref{prop:stability},
$h(t)=1$ and $\theta'(t)=\alpha b_t$ for $r<t<s$.
The estimates~\eqref{D1} and~\eqref{D2}, which use only~\eqref{maximal},
give $\avg{\mathcal D}=0$ for almost every $t$. Since $\mathcal D\ge0$,
polar integration gives $\mathcal D=0$ and hence $Q=\lambda=1$
almost everywhere on $A$. At such points, with $z=p+te$, we have
\[
 J_F=\frac{b_t^n}{K},\qquad
 \frac K{b_t}=|L^{-1}e|\le\|L^{-1}\|
 \le (K^{n-1}/J_F)^{1/n}=\frac K{b_t}.
\]
It follows that $Le=\alpha b_t e$. In particular, the radial
speed is $|DF(z)e|=\alpha b_t=\theta'(t)$ almost everywhere.
The outer dilatation bound in~\eqref{distort} gives
$\|DF(z)\|\le K^{(n-2)/n}b_t$.

Since $b_t$ is bounded above and away from zero on $[r,s]$,
these bounds and the Lusin $N$ property of $F$ give locally
essentially bounded differentials for $F$ on $A$ and for $F^{-1}$
on $F(A)$. Both maps are therefore locally Lipschitz, by their
local Sobolev regularity in charts. By polar integration, for
almost every $\xi$ the curve $t\mapsto F(p+t\xi)$ has speed
$\theta'(t)$ for almost every $t\in(r,s)$. Integrating on compact
subintervals and then using continuity in $t$ and $\xi$, we obtain
\[
 d_{\Sn}\big(F(p+t_1\xi),F(p+t_2\xi)\big)
 \le\theta(t_2)-\theta(t_1)
\]
for all $r\le t_1<t_2\le s$ and $\xi\in\mathbb S^{n-1}$, where
$d_{\Sn}$ denotes geodesic distance.

By equality in the spherical isoperimetric inequality
\cite{sphere,Fusco}, $U_r$ agrees up to a null set with an open
cap of radius $\theta(r)$ centered at some $y_0\in\Sn$.
For $t\in[r,s]$, compactness of $\overline B(p,t)$ and the fact
that $F$ is a homeomorphism onto an open set give
$\overline U_t=F(\overline B(p,t))$ and
$U_t=\operatorname{int}\overline U_t$. Two open sets that agree
up to a null set have the same closure. Since an open cap is also
the interior of its closure, $U_r$ is exactly this cap.

Since $F(S_r)=\partial U_r$, the distance estimate along rays
gives, for $r\le u<t\le s$,
\[
 d_{\Sn}(y_0,F(p+u\xi))
 \le \theta(r)+\theta(u)-\theta(r)=\theta(u)<\theta(t).
\]
Together with the description of $U_r$, this shows that $U_t$
lies in the open cap of radius $\theta(t)$ centered at $y_0$.
The two sets have equal volume, so the same closure argument
gives equality. Thus all the caps have the same center.

Choose $O\in O(n+1)$ with $O\Pi(0)=y_0$. Since $F(S_t)=\partial U_t$,
there is a homeomorphism $\Phi_t$ of $\mathbb S^{n-1}$ onto itself
such that
\[
 O^{-1}F(p+t\xi)
 =\big(\sin\theta(t)\,\Phi_t(\xi),-\cos\theta(t)\big).
\]
The reverse triangle inequality for distances from $y_0$ shows that
the distance estimate along each ray is an equality. Taking the
inner product of the last display at $t_1$ and $t_2$ therefore gives
\[
 \sin\theta(t_1)\sin\theta(t_2)
 \big(1-\langle\Phi_{t_1}(\xi),\Phi_{t_2}(\xi)\rangle\big)=0.
\]
Both sine factors are positive. Hence $\Phi_t=\Phi$ is independent
of $t$, and $T(t)=c_0t^\alpha$ gives the asserted formula for $F$.

Restricting $F$ and $F^{-1}$ to a fixed sphere $S_t$ with $r<t<s$
and its image shows that $\Phi$ and $\Phi^{-1}$ are locally
Lipschitz, hence Lipschitz by compactness. The radial derivative
of $F$ is orthogonal to the tangential image, and the tangential
singular values of $DF$ are $b_t$ times those of $D\Phi$.
Consequently, almost everywhere,
\[
 \alpha b_t^n J_\Phi(\xi)=J_F(p+t\xi)=\alpha b_t^n.
\]
Thus $J_\Phi=1$ almost everywhere, and the area formula implies
that $\Phi$ preserves surface area. The claimed bounds for its
singular values follow from the bounds for $DF$.

Conversely, suppose that $F$ has the stated form on $A$. For
$r<t<s$, surjectivity of $\Phi$ and the formula for $\Pi$ give
\[
 \partial U_t=F(S_t)=
 \{y\in\Sn:d_{\Sn}(y,O\Pi(0))=2\arctan(c_0t^\alpha)\}.
\]
The connected set $U_t$ is both open and closed relative to
$\Sn\setminus F(S_t)$, so it is one of the two components.
For $r<u<t$, it contains $F(S_u)$, whose points are closer to
$O\Pi(0)$ than those of $F(S_t)$. Hence $U_t$ is the cap centered
at $O\Pi(0)$ of radius $2\arctan(c_0t^\alpha)$. This gives
$T(t)=c_0t^\alpha$ on $(r,s)$ and, by continuity, on $[r,s]$.
Therefore $\Delta_p(r,s)=(K\alpha-1)\log(s/r)=0$.
\end{proof}

\begin{proof}[Proof of Theorem~\ref{thm:rigid}]
Lemma~\ref{lem:growth} gives~\eqref{deficit}. Suppose that
$\Delta_p(r,s)=0$ and write $F$ as in Proposition~\ref{prop:angular}.
Under~\eqref{H}, Proposition~\ref{prop:stability} gives $L=b_tB_e$
almost everywhere on $A$, since $Q=1$ there almost everywhere.
For $F_0(p+te)=\Pi(c_0t^\alpha e)$, the radial and tangential
stretches are $\alpha b_t$ and $b_t$, respectively, with orthogonal
images. Thus
\begin{equation}\label{eq:pullback}
 DF^*DF=b_t^2B_e^2=DF_0^*DF_0
 \qquad\text{almost everywhere on }A.
\end{equation}
Restricting~\eqref{eq:pullback} to the tangent spaces of $S_t$
and using the formula for $F$ in Proposition~\ref{prop:angular},
we see that $D\Phi$ is a linear isometry almost everywhere
on $\mathbb S^{n-1}$.

Extend $\Phi$ homogeneously by $P(\rho\xi)=\rho\Phi(\xi)$ for
$\rho>0$. Both $P$ and $P^{-1}$ are locally Lipschitz on
$\R^n\setminus\{0\}$. For almost every $\rho\xi$,
\begin{equation}\label{eq:cone}
 DP(\rho\xi)(a\xi+v)=a\Phi(\xi)+D\Phi(\xi)v
 \qquad(a\in\R,\ v\perp\xi).
\end{equation}
The two terms are orthogonal, so $DP$ is an isometry almost
everywhere. The same holds for $D(P^{-1})$ by the chain rule
and local bi-Lipschitz continuity.

For nonantipodal unit vectors $\xi,\eta$, the segment $[\xi,\eta]$
has positive distance from the origin. Mollify $P$ near the segment
with a nonnegative smooth approximate identity. By convexity of
the operator norm, each mollification of sufficiently small radius
has differential of norm at most $1$ on the segment. Integration
and uniform convergence give $|\Phi(\xi)-\Phi(\eta)|\le|\xi-\eta|$.
Continuity extends this inequality to antipodal pairs, and applying
it to $\Phi^{-1}$ gives equality for all pairs. Thus $\Phi$ preserves
inner products. Its values on an orthonormal basis determine an
orthogonal map $R\in O(n)$ with $\Phi(\xi)=R\xi$ for every $\xi$.
Absorbing $\operatorname{diag}(R,1)$ into $O$ yields~\eqref{rigid}.

Conversely, \eqref{rigid} is the case $\Phi=\mathrm{id}$ in
Proposition~\ref{prop:angular}, so it implies $\Delta_p(r,s)=0$.
\end{proof}

\subsection{An area-preserving twist of the sphere}

When $n=2$ or $K=1$, the upper bound for the singular values of
$D\Phi$ in Proposition~\ref{prop:angular} is $1$. Since their
product is $1$, they are all equal to $1$ almost everywhere.
The proof of Theorem~\ref{thm:rigid} then gives~\eqref{rigid}
under~\eqref{maximal} alone. For $n\ge3$ and $K>1$, the next
example shows that the angular map need not be an isometry.

\begin{example}\label{ex:twist}
For every $n\ge3$ and $K>1$ there exists a quasiconformal
self-homeomorphism $f$ of $\R^n$ with $K(f)=K^{n-1}$ such that,
for $S$ equal to the identity, $\Delta_0(r,s)=0$ for all $0<r<s$,
but both~\eqref{rigid} and~\eqref{stability} fail on every annulus
centered at the origin.

Choose $\ep>0$ so that $1+\ep<K^{(n-2)/n}$. Let $R_\beta$ denote
rotation through angle $\beta$ in $\R^2$. Define
\[
 \Psi(z)=\big(R_{\ep z_3}(z_1,z_2),z_3,\ldots,z_n\big),\qquad
 \Phi=\Psi|_{\mathbb S^{n-1}}.
\]
The inverse is obtained by replacing $\ep$ by $-\ep$.
The matrix $D\Psi$ is block upper triangular with diagonal
blocks $R_{\ep z_3}$ and $I_{n-2}$, so $\det D\Psi=1$.
Differentiating $|\Psi(z)|^2=|z|^2$ gives
\[
 \langle D\Psi(\xi)v,\Phi(\xi)\rangle=\langle v,\xi\rangle
 \qquad(\xi\in\mathbb S^{n-1},\ v\in\R^n).
\]
Thus $D\Psi$ maps tangent vectors to tangent vectors and sends
the unit normal to a vector with outward normal component $1$.
It follows that the tangential Jacobian is $J_\Phi=|\det D\Psi|=1$.
The term arising from differentiation of the rotation angle has
length $\ep|v_3|\sqrt{\xi_1^2+\xi_2^2}\le\ep|v|$. Applying this
estimate to both signs of $\ep$ gives
$\|D\Phi\|,\|D(\Phi^{-1})\|\le1+\ep$.

Set $f(0)=0$ and $f(t\xi)=t^\alpha\Phi(\xi)$ for $t>0$.
This is a homeomorphism of $\R^n$ onto itself with inverse
$f^{-1}(t\xi)=t^K\Phi^{-1}(\xi)$ for $t>0$. We have
\[
 Df(t\xi)(a\xi+v)=t^{\alpha-1}
 \big(\alpha a\Phi(\xi)+D\Phi(\xi)v\big)
 \qquad(a\in\R,\ v\perp\xi).
\]
The two summands are orthogonal. After division by $t^{\alpha-1}$,
the radial singular value is $\alpha$, and the tangential singular
values lie in $[(1+\ep)^{-1},1+\ep]$ and have product $1$.
Since $1+\ep<K$, the least stretch is $\alpha t^{\alpha-1}$.
In particular, $H(z,f)\le K(1+\ep)$ for $z\ne0$, while
$H(0,f)=1$ since $|f(z)|=|z|^\alpha$. Thus $f$ is quasiconformal
by~\cite[Theorem~34.1]{lectures}. Since $J_f(t\xi)=\alpha t^{n(\alpha-1)}$,
the formulas in Section~\ref{subsec:analytic} give
\[
 K_I(f)=\alpha^{1-n}=K^{n-1},\qquad
 K_O(f)\le K(1+\ep)^n<K^{n-1}.
\]
Hence $K(f)=K^{n-1}$.

For $F=\Pi\circ f$, the identity $f(B(0,t))=B(0,t^\alpha)$ gives
$T_0(t)=t^\alpha$ for all $t>0$. Thus $\Delta_0(r,s)=0$ on every
annulus centered at the origin. On the other hand,
$D\Phi(e_1)e_3=e_3+\ep e_2$, so
\[
 H(te_1,f)\ge K\sqrt{1+\ep^2}>K\qquad(t>0).
\]
This rules out~\eqref{rigid}, since its right-hand side has
linear dilatation $K$ at every point of the annulus and $\Pi$
is conformal.

Finally, $Q=1$ and
\[
 |L(te_1)e_3|=|DF(te_1)e_3|=b_t\sqrt{1+\ep^2}
 >b_t=|b_t B_{e_1}e_3|.
\]
By continuity, the weighted error in~\eqref{stability} is positive
on an open subset of each such annulus. The left-hand side is
therefore positive while the right-hand side vanishes.
\end{example}

\subsection*{Competing Interests.}
The authors declare no competing interests.

\subsection*{AI Declaration}
During the preparation of this manuscript, the authors used ChatGPT 6 Pro (OpenAI) to assist in checking the mathematical proofs and improving the language and clarity of the exposition. The authors critically reviewed all AI-generated suggestions and independently checked the mathematical arguments. The authors take full responsibility for the correctness of the mathematical results and the accuracy and integrity of the final manuscript.

\Needspace{10\baselineskip}
\pdfbookmark[1]{\refname}{references}


\begin{thebibliography}{99}
\setlength{\itemsep}{2pt}
\bibitem{AVV}
G.~D. Anderson, M.~K. Vamanamurthy and M. Vuorinen.
\newblock Dimension-free quasiconformal distortion in $n$-space.
\newblock \emph{Trans. Amer. Math. Soc.} \textbf{297} (1986), no.~2, 687--706.
\newblock \href{https://doi.org/10.1090/S0002-9947-1986-0854093-5}{DOI: 10.1090/S0002-9947-1986-0854093-5}.

\bibitem{AVV88}
G.~D. Anderson, M.~K. Vamanamurthy and M. Vuorinen.
\newblock Sharp distortion theorems for quasiconformal mappings.
\newblock \emph{Trans. Amer. Math. Soc.}
\textbf{305} (1988), no.~1, 95--111.
\newblock \href{https://doi.org/10.1090/S0002-9947-1988-0920148-1}
{DOI: 10.1090/S0002-9947-1988-0920148-1}.


\bibitem{sphere}
V. B\"ogelein, F. Duzaar and N. Fusco.
\newblock A quantitative isoperimetric inequality on the sphere.
\newblock \emph{Adv. Calc. Var.} \textbf{10} (2017), no.~3, 223--265.
\newblock \href{https://doi.org/10.1515/acv-2015-0042}{DOI: 10.1515/acv-2015-0042}.


\bibitem{Fusco}
N. Fusco.
\newblock The quantitative isoperimetric inequality and related topics.
\newblock \emph{Bull. Math. Sci.} \textbf{5} (2015), no.~3, 517--607.
\newblock \href{https://doi.org/10.1007/s13373-015-0074-x}{DOI: 10.1007/s13373-015-0074-x}.

\bibitem{GO}
F.~W. Gehring and B.~G. Osgood.
\newblock Uniform domains and the quasi-hyperbolic metric.
\newblock \emph{J. Analyse Math.} \textbf{36} (1979), no.~1, 50--74.
\newblock \href{https://doi.org/10.1007/BF02798768}{DOI: 10.1007/BF02798768}.

\bibitem{Klo}
B.~R. Kloeckner.
\newblock Curvatures and anisometry of maps.
\newblock \emph{Comm. Anal. Geom.} \textbf{23} (2015), no.~2, 319--348.
\newblock \href{https://doi.org/10.4310/CAG.2015.v23.n2.a4}{DOI: 10.4310/CAG.2015.v23.n2.a4}.

\bibitem{Liouville}
Yu.~G. Reshetnyak.
\newblock Liouville's theorem on conformal mappings for minimal regularity assumptions.
\newblock \emph{Siberian Math. J.} \textbf{8} (1967), no.~4, 631--634.
\newblock \href{https://doi.org/10.1007/BF02196483}{DOI: 10.1007/BF02196483}.

\bibitem{lectures}
J. \Vaisala.
\newblock \emph{Lectures on $n$-Dimensional Quasiconformal Mappings}.
\newblock Lecture Notes in Mathematics \textbf{229}, Springer, Berlin, Heidelberg, 1971.
\newblock \href{https://doi.org/10.1007/BFb0061216}{DOI: 10.1007/BFb0061216}.

\bibitem{embedding}
J. \Vaisala.
\newblock Quasi-symmetric embeddings in Euclidean spaces.
\newblock \emph{Trans. Amer. Math. Soc.} \textbf{264} (1981), no.~1, 191--204.
\newblock \href{https://doi.org/10.1090/S0002-9947-1981-0597876-7}{DOI: 10.1090/S0002-9947-1981-0597876-7}.

\bibitem{free}
J. \Vaisala.
\newblock The free quasiworld. Freely quasiconformal and related maps in Banach spaces.
\newblock \emph{Banach Center Publ.} \textbf{48} (1999), 55--118.
\newblock \href{https://doi.org/10.4064/-48-1-55-118}{DOI: 10.4064/-48-1-55-118}.

\bibitem{Vu88}
M. Vuorinen.
\newblock \emph{Conformal Geometry and Quasiregular Mappings}.
\newblock Lecture Notes in Mathematics \textbf{1319},
Springer-Verlag, Berlin, 1988.
\newblock \href{https://doi.org/10.1007/BFb0077904}
{DOI: 10.1007/BFb0077904}.
\end{thebibliography}
\end{document}